%% file: main.tex
\documentclass[11pt,letterpaper]{amsart}
\usepackage[utf8]{inputenc}
\input{content/manuscript-preamble.tex}

\usepackage[margin=1in]{geometry}
\usepackage{etoolbox}
\usepackage[unicode,hidelinks,linktoc=page,pdfencoding=auto]{hyperref}
\hypersetup{pdftitle={Continuous Hyperfiniteness},
  pdfauthor={Hyung Mook Kang and Steve Jackson},pdflang={en-US},
  bookmarksnumbered=true,bookmarksdepth=3}

\AddToHook{begindocument/before}{\catcode`\^=12\relax\catcode`\_=12\relax}
\allowdisplaybreaks
\makeatletter
\renewcommand{\@settitle}{\begin{center}\Large\bfseries\@title\end{center}}
\patchcmd{\@setauthors}{\MakeUppercase{\authors}}{\authors}{}{}
\patchcmd{\@setauthors}{\footnotesize}{\normalsize}{}{}
\patchcmd{\subsection}{-.5em}{.25\linespacing}{}{}
\renewenvironment{proof}[1][\proofname]{\par
  \pushQED{\qed}\normalfont\topsep6\p@\@plus6\p@\relax
  \trivlist\itemindent0pt
  \item[\hskip\labelsep\scshape #1\@addpunct{.}]\ignorespaces
}{\popQED\endtrivlist\@endpefalse}
\tikzset{every picture/.append style={execute at begin picture={%
  \pgfsetxvec{\pgfpoint{1.4cm}{0pt}}%
  \def\normalsize{\fontsize{12}{14.5}\selectfont}\let\small\normalsize}}}
\AddToHook{cmd/@makecaption/before}{%
  \pdfbookmark[3]{Figure \thefigure. Schematic arrangement of the clopen covers}{clopen-covers}}
\makeatother

\title{Continuous Hyperfiniteness}
\author{Hyung Mook Kang}
\author{Steve Jackson}
\date{}
\thanks{Copyright 2026 by Hyung Mook Kang\nopunct}

\begin{document}
\begin{abstract}
\input{content/abstract.tex}
\end{abstract}
\maketitle
\pdfbookmark[1]{Contents}{contents}
\tableofcontents
\input{content/body.tex}

\end{document}

%% file: content/manuscript-preamble.tex
\usepackage{amsmath, amsfonts, amssymb, amsthm}
\usepackage{xcolor} %used to color texts
\usepackage{indentfirst} %used to indent first paragraph
\usepackage{bbm}  %used for lowercase mathbb
\usepackage{ulem} %used to strikethrough paragraphs
\usepackage{cancel} %used to cancel sentences
\usepackage{breqn} %used to automatically break %use dmath
\usepackage[most]{tcolorbox} %used to strikeout paragraphs %use \begin{tcbstrikeout} for striking out
\usepackage{framed} %used to put paragraphs in box
\usepackage{contour} %used to use \mycontour
\contourlength{1pt}

\usetikzlibrary{patterns} %used to split long equations automatically %use \begin{dmath}
\pgfdeclarepatternformonly{mystrikeout}{\pgfqpoint{-1pt}{-1pt}}{\pgfqpoint{11pt}{11pt}}{\pgfqpoint{10pt}{10pt}}%
{
  \pgfsetlinewidth{0.4pt}
  \pgfpathmoveto{\pgfqpoint{0pt}{0pt}}
  \pgfpathlineto{\pgfqpoint{10.1pt}{10.1pt}}
  \pgfusepath{stroke}
}
\newtcolorbox{tcbstrikeout}{breakable,
 enhanced jigsaw,
 opacityback=0,
 parbox=false,
 boxrule=0mm,
 top=0mm,bottom=0pt,left=0pt,right=0pt,
 boxsep=0pt,
 frame hidden,
 finish={\fill[pattern=mystrikeout] (frame.north west) rectangle (frame.south east);}
}
\usepackage{newunicodechar}
\usepackage{bm} % used to boldface math symbols

\newtheorem{Theorem}{Theorem}[section]
\newtheorem{Question}[Theorem]{Question}
\newtheorem{Proposition}[Theorem]{Proposition}
\newtheorem{Lemma}[Theorem]{Lemma}

\newtheorem{Corollary}[Theorem]{Corollary}

\newtheorem{Claim}{Claim}
\newtheorem{WTS}{WTS}

\theoremstyle{definition} %used to remove italic
\newtheorem{Remark}[Theorem]{Remark}
\newtheorem{Definition}[Theorem]{Definition}
\newtheorem{Example}[Theorem]{Example}

%% file: content/abstract.tex
It has been a long-standing problem, posed by Weiss (1984),  whether any Borel action of a countable amenable group on a standard Borel space gives rise to a hyperfinite Borel equivalence relation. It is possible to consider this question in a continuous setting, with the action being continuous, and the space being zero dimensional second countable Hausdorff, to see whether the induced orbit equivalence relation is continuously hyperfinite, liminf of $G$-clopen finite equivalence relations, continuously embeddable into $E_0$, or continuously reducible to $E_0$. We discuss that the one implies the other, but not necessarily the other way around. Also, we discuss the continuous analogue of the Borel asymptotic dimension and show that for a continuous and free $\mathbb{Z}^d$ shift action, its piecewise continuous chromatic number is $3$. Finally, we discuss the continuous embedding of the action of $G = \mathbb{Z}^d \times L$ where $L$ is countable locally finite, into $E_0$.

%% file: content/body.tex
\section{Notations and Introduction}
For an introduction to descriptive set theory, see \cite{CDST}. For an introduction to countable Borel equivalence relations, see \cite{K2024}.
\par
For the set of all natural numbers including $0$, we use $\omega$. If we want to use the set of all natural numbers excluding $0$, we use $\mathbb{N}$. For a countable group $G$ with an injective enumeration (using $\omega$) and $n \in \omega$, $G \upharpoonright n + 1$ is the set of the first $n+1$ elements in $G$. If $G$ is finite of size $m \in \mathbb{N}$ and $n>m$, let $G \upharpoonright n = G \upharpoonright m$.
\par
Let ${\{ {A_n}\} _n}$ be a sequence of sets. Then we define $\lim {\inf _n}{A_n}: = \bigcup\nolimits_{N \in \omega } {\bigcap\nolimits_{n \geq N} {{A_n}} }$ and $\lim {\sup _n}{A_n}: = \bigcap\nolimits_{N \in \omega } {\bigcup\nolimits_{n \geq N} {{A_n}} }$. We call these sets the \textbf{liminf} of ${\{ {A_n}\} _n}$ and the \textbf{limsup} of ${\{ {A_n}\} _n}$ respectively. Let $A,B \subseteq X$. We say $A$ \textbf{meets} $B$ if $A \cap B \ne \emptyset$. We say $B$ \textbf{hits or misses} $A$ if either $B \subseteq A$ or $B \cap A = \emptyset$ and $A$ \textbf{divides} $B$ if $B$ does not hit or miss $A$ (i.e., $B \cap A \ne \emptyset$ and $B \cap (X \setminus A) \ne \emptyset$). Similarly, for a collection of sets $\mathcal{A} \subseteq \mathcal{P}(X)$, $B$ \textbf{hits or misses} $\mathcal{A}$ if $B$ hits or misses $A$ for every $A \in \mathcal{A}$ and $\mathcal{A}$ \textbf{divides} $B$ if $A$ divides $B$ for some $A \in \mathcal{A}$.
\par
Topological spaces are always considered nonempty. Let $X$ be a topological space and $Y \subseteq X$ be a subspace of $X$. Let $A \subseteq Y$. Then it is easy to show that if $Y$ is clopen in $X$, $A$ is clopen in $Y$ if and only if $A$ is clopen in $X$. 
\par 
Fix a topological space $X$ for the rest of this section. We say $X$ is \textbf{zero dimensional} if $X$ admits a clopen basis. It is almost immediate from the definition that if $X$ is zero dimensional then $X$ is completely regular. Therefore, if $X$ is zero dimensional second countable Hausdorff space, $X$ is metrizable by Urysohn's metrization theorem. A space is said to be \textbf{Polish} if it is a completely metrizable second countable space. It is a well known fact in descriptive set theory that for a subspace $A$ of a Polish space $X$, $A$ is also Polish if and only if $A$ is a $G_\delta$ subset of $X$, where a set is $G_\delta$ if it is a countable intersection of open sets. Therefore, any zero dimensional second countable Hausdorff subspace of a Polish space which is not $G_\delta$ is not Polish. For example, $\mathbb{Q}$ (as a subspace of $\mathbb{R}$) and $\mathbb{Q} \times X$ (where $X$ is zero dimensional Polish) are zero dimensional second countable Hausdorff spaces which are not Polish.  Meanwhile, any zero dimensional second countable Hausdorff compact space is zero dimensional compact metrizable space, therefore zero dimensional compact Polish space. The zero dimensional Polish spaces we'll be using often will be the Cantor space $2^\omega$ and the Baire space $\omega^\omega$. Both spaces have the basic open (in fact clopen) sets of the form $N_s = \{ x : s \subset x \}$ for some $s \in 2^{<\omega} \textup{ or } \omega^{<\omega}$, where for a set $A$, $A^{<\omega}$ is the set of all (finite) sequences of $A$. The canonical compatible metric on $2^{\omega}$ or $\omega^{\omega}$ is $d(x,y) = \frac{1}{2^i}$, where $x,y \in $ $2^{\omega}$ or $\omega^{\omega}$ and $i$ is the smallest $i$ such that $x$ and $y$ disagree. That is, $x(i) \ne y(i)$ and $x(j) = y(j)$ for all $j < i$. $i$ can be infinity with $2^{-\infty } = 0$, in this case $x = y$. If $X$ is a Polish space and ${\mathbb{B}} \upharpoonright X$ is its Borel $\sigma$-algebra, there can be infinitely many Polish topologies on $X$ with the same Borel $\sigma$-algebra as ${\mathbb{B}} \upharpoonright X$ (See \cite{CDST}, Section 13). Hence, if we want to emphasize its Borel sets and ignore a specific Polish topology, we call $X$ a \textbf{standard Borel space}.
\par
Let $\rho : X \times X \rightarrow [0, \infty]$. Then $\rho$ is an \textbf{extended metric} on $X$ if $\rho$ follows the metric axioms while allowing $\infty$ as a value. In this case, we say $(X,\rho )$ is an \textbf{extended metric space}.
For such $(X,\rho )$, let $V \subseteq X$ and $\infty > r > 0$. Define $B_{\rho}(V;r)$ to be the closed ball of $V$ with radius $r$. That is, 
\[
B_\rho(V;r) = \{x\in X:\exists v\in V,\ \rho(x,v)\le r\}.
\]
All the balls we use in this paper are going to be closed balls. Similarly, if a group $G$ is acting on $X$ and $r$ is a finite subset of $G$ containing the identity, let $B(V;r) = \{ x \in X:\exists g \in r\,\,g \cdot x \in V\}$. Note that $B(V;r) = r^{-1} \cdot V$. Let $A \subseteq X$ and $r > 0$. Define the \textbf{$r$-hopping equivalence relation} ${\mathfrak{F}_r}(A)$ on $A$ as 
\begin{multline*}
    x{\mathfrak{F}_r}(A)y\,\, \Leftrightarrow \,\,x,y \in A \,\,\&\,\, \exists n \in \omega \,\,\exists {x=x_0},{x_1}, \cdots ,{x_{n+1} = y} \in A \\ 
    \,\,\rho ({x_0},{x_1}) \leq r\,\,\& \,\,\rho ({x_1},{x_2}) \leq r\,\,\& \,\, \cdots \,\,\& \,\,\rho ({x_{n}},x_{n+1}) \leq r.
\end{multline*}
Similarly, for a finite subset $r$ of $G$ containing the identity, define the \textbf{$r$-hopping equivalence relation} ${\mathfrak{F}_r}(A)$ on $A$ as
\begin{multline*}
    x{\mathfrak{F}_r}(A)y\,\, \Leftrightarrow \,\,x,y \in A \,\,\&\,\,\exists n \in \omega \,\,\exists {x = x_0},{x_1}, \cdots ,{x_{n + 1} = y} \in A \\ 
    (x_1 \in r \cdot x_0 \,\, \textup{or} \,\, x_0 \in r \cdot x_1 ) \,\,\& \,\, (x_2 \in r \cdot x_1 \,\, \textup{or} \,\, x_1 \in r \cdot x_2 ) \,\,\& \,\, \cdots \\ 
    \& \,\, (x_{n+1} \in r \cdot x_{n} \,\, \textup{or} \,\, x_{n} \in r \cdot x_{n+1} ).
\end{multline*}
Fix a countable discrete group $G$ and an action on a topological space $X$ for the rest of this section. We say the action is \textbf{continuous} or \textbf{Borel} if the action as a map from $G \times X$ to $X$ is continuous or Borel. For any $x \in X$, define $[x] = G \cdot x$ to be the orbit of $x$ in this action. Also, define $G_x = \{ g \in G : g \cdot x = x \}$ to be the stabilizer of $x$ in $G$, and we say $g \in G$ fixes $x$ if $g \in G_x$. Define $E_G^X$ to be the induced orbit equivalence relation by the action of $G$ on $X$, i.e., $xE_G^Xy$ iff $g \cdot x = y$ for some $g \in G$. The \textbf{free part} of $X$ (with $G$ acting on $X$), $F_{G}(X)$, is the subset of $X$ where the action is free, i.e., $x \in F_{G}(X) \Leftrightarrow \forall g \in G \setminus \{ {1_G}\} \,\, g \cdot x \ne x$. If the group $G$ is clear from the context we will omit the subscript and write it as $F(X)$. It is easy to see that if the action is continuous and $X$ is Hausdorff, the set $\{(x,y) \in X \times X : g \cdot x = y \}$ is closed in $X \times X$ so that $F(X)$ is a $G_{\delta}$ subset of $X$. Hence, if $X$ is Polish, $F(X)$ is a Polish subspace of $X$. For the complement of $F(X)$, we call it the \textbf{non-free part} of $X$. If $G$ is finitely generated with a finite generating set $S$ not containing the identity, define the induced distance function $\rho = \rho_S$ on $X$ by 
\[
\rho(x, y) = 
\begin{cases} 
\infty \hspace{5cm} (\text{if } x \not{E_G^X} y) \\
\min \left\{ n \in \omega : 
\begin{array}{l}
 h_1, h_2, \ldots, h_n \in S \cup S^{-1}, \, \\
\, h_1 h_2 \cdots h_n \cdot x = y
\end{array}
\, \right\} \\ \hspace{5cm} (\text{if } g \cdot x = y \text{ for some } g \in G)
\end{cases}
.
\]
If $G$ is infinitely generated with an infinite generating set $S$, let $G: = {\{ {g_i}\} _i}$ be an injective enumeration of $G$ with $g_0 = 1_G$. Let $w:S \cup S^{-1} \cup \{1_G\} \to \omega$ be such that $w(1_G) = 0$, for any $s \in S \setminus \{ 1_G \}$, $w(s) = w(s^{-1}) \geq 1$ and for any $R \in \omega$, there are only finitely many $s \in S$ such that $w(s) \leq R$. Considering this function as a weight, define $\rho$ by
\[
\rho(x, y) = 
\begin{cases} 
\infty \hspace{5cm} (\text{if } x \not{E_G^X} y) \\
\min \left\{ \sum_{i=1}^n w(h_i) : 
\begin{array}{l}
n \in \omega, \, h_1, h_2, \ldots, h_n \in S \cup S^{-1}, \, \\
g = h_1 h_2 \cdots h_n, \, g \cdot x = y
\end{array}
\right\} \\ \hspace{5cm} (\text{if } g \cdot x = y \text{ for some } g \in G)
\end{cases}
.
\]
In either case, $(X,\rho )$ also becomes a proper extended metric space, where an extended metric space is proper if $B_{\rho}(x;r)$ is finite for all $x \in X$ and $r > 0$. 
\par
Let $R \subseteq X \times X$. We say $R$ is a \textbf{(symmetric) graph} if $R$ is irreflexive and symmetric. If $R$ is a graph on $X$, we say a map $c:X \rightarrow \kappa$, where $\kappa$ is a natural number with the discrete topology, is a \textbf{(proper) coloring} if for any $x, y \in X$, if $xRy$, then $c(x) \ne c(y)$. If this $c$ is continuous or Borel, we say $c$ is a \textbf{continuous coloring} or a \textbf{Borel coloring}. Define the \textbf{standard chromatic number} of $R$ as the least $\kappa$ where there exists a coloring $c:X \rightarrow \kappa$. We also define  \textbf{continuous chromatic number} and \textbf{Borel chromatic number} similarly, requiring $c$ to be continuous or Borel. For a generating set $S$ of $G$, we define the \textbf{Schreier graph} of this action of $G$ on $X$ as follows. For $x, y \in X$, the two are connected by an edge if $x \ne y$ and there is an $s \in S$ such that $x = s \cdot y$ or $y = s \cdot x$.
\par
Let $E \subseteq X \times X$. Then $E$ can be an equivalence relation \textbf{on its field}, where ${\text{Field}}(E): = \{ x \in X:xEx\}$. If ${\text{Field}}(E) = X$, we say $E$ is an equivalence relation on $X$. If $E$ is an equivalence relation, we say an \textbf{$E$-class} as an equivalence class of $E$. For $x \in X$, $[x]_E$ is the $E$-class containing $x$. 
\par
Fix an extended metric $\rho$ on $X$ and an equivalence relation $E$ on $X$ for the rest of this section. If $S$ is a finite generating set of $G$ not containing the identity and $C$ is an $E$-class, define the boundary of $C$ as $\partial C: = \{ x \in C:\exists s \in S \cup {S^{ - 1}} \,\,s \cdot x \notin C\}$, the interior of $C$ as $\operatorname{int} C: = C \setminus \partial C$, the boundary of $E$ as $\partial E: = \{ x: xEx \,\,\&\,\, \exists s \in S \cup {S^{ - 1}} \,\,x \not E s \cdot x\}$ and the interior of $E$ as $\operatorname{int} E: = {\text{Field}}(E) \setminus \partial E$. We say that $E$ is \textbf{finite} if each equivalence class of $E$ is finite, \textbf{uniformly finite} if there is an $n \in \mathbb{N}$ such that each $E$-class has size at most $n $, \textbf{uniformly bounded} if there is a finite subset $K$ of $G$ containing the identity such that $\forall x \in X\,\,[x]_E \subseteq K \cdot x$ or if there is $r > 0$ such that $\forall x \in X\,\,[x]_E \subseteq B_{\rho}(x;r)$. In each case, we say $E$ is uniformly finite by $n$ and $E$ is uniformly bounded by $K$ or $r$. $E$ being uniformly bounded easily implies uniformly finite, but not necessarily the other way around. 
For example, let $Y=\omega\cup\{\infty\}$ be the one-point compactification of the discrete space $\omega$, and put $X=Y\times 2^\omega$. Then $X$ is a zero dimensional perfect compact Polish space (Hence $X$ is homeomorphic to $2^\omega$). Let $G=S_{<\infty}(\omega)$ be the group of all finitely supported permutations of $\omega$. For $g\in G$, let $\operatorname{supp}(g) =\{n\in\omega:g(n)\ne n\}$. Thus $\operatorname{supp}(g)$ is finite for every $g\in G$. Define a continuous action of $G$ on $X$ by $g\cdot(n,z)=(g(n),z)$ and $g\cdot(\infty,z)=(\infty,z)$, where $n\in\omega$ and $z\in2^\omega$. Define an equivalence relation $E$ on $X$ whose equivalence classes are $[(2n,z)]_E=[(2n+1,z)]_E =\{(2n,z),(2n+1,z)\}$ and $[(\infty,z)]_E=\{(\infty,z)\}$. Clearly, $E\subseteq E_G^X$ and $E$ is uniformly finite (by $2$). We are left to show that $E$ is not uniformly bounded. Suppose $E$ is uniformly bounded by a finite  $K\subseteq G$ containing the identity. Let $F=\bigcup_{g\in K}\operatorname{supp}(g)$. Then $F$ is finite. Take $n$ large so that $2n,2n+1\notin F$. Fix $z\in2^\omega$ and let $x=(2n,z)$. For every $g\in K$, we have $g(2n)=2n$, so $g\cdot x=(g(2n),z)=(2n,z)=x$. Therefore, $K\cdot x=\{x\}$ but $[x]_E=\{(2n,z),(2n+1,z)\}$. Thus $[x]_E\not\subseteq K\cdot x$, which is a contradiction.
On the other hand, if $E = \mathfrak{F}_r(A)$ for some $A \subseteq X$ and $r$, then the reverse holds. In fact, if $\mathfrak{F}_r(A)$ is uniformly finite by some $n \in \mathbb{N}$ and $r$ is a finite subset of $G$ containing the identity, it is easy to see that $\mathfrak{F}_r(A)$ is uniformly bounded by $(r \cup r^{-1})^n$. 

If the action of $G$ on $X$ is Borel, it is easy to see that $E_G^X$ is Borel. On the other hand, by Feldman-Moore, if $E$ is a countable Borel equivalence relation on $X$ (where $E$ is \textbf{countable} if all the equivalence classes of $E$ are countable) and $X$ is a standard Borel space, then there is a countable discrete group $H$ and a Borel action on $X$ such that $E = E_H^X$. This motivated Kechris et al. to study the classification problem of countable Borel equivalence relations. For more information, see \cite{K2024}. Two of the central problems in the theory of countable equivalence relations are the Union Problem, whether the increasing union of hyperfinite equivalence relations are always hyperfinite, and the question of whether every orbit equivalence relation of a Borel action of a countable amenable group is hyperfinite. The former is conventionally attributed to Dougherty, Jackson and Kechris in \cite{DJK}, and the latter is first proposed by Weiss in \cite{W}. The following partial results have been obtained for the latter problem. Weiss in the unpublished paper, proved for $\mathbb{Z}^d$. Gao and Jackson (2007) in \cite{GJ} proved for countable Abelian groups using the orthogonality/fractalization technique. Subsequently  Schneider and Steward (2013) proved in \cite{SS} for locally nilpotent groups, and using Borel asymptotic dimension, Conley, Jackson, Marks Seward and Tucker-Drob (2020) in \cite{CJMST} for polycyclic groups. In this paper, we will focus on the continuous version of this problem, as we will see in the next section.

The next lemma is introduced in the proof of \cite{DJK}, Proposition 1.2.
\begin{Lemma} \label{embed into 2^wxG}
Let $X$ be a zero dimensional second countable Hausdorff space with $G$ continuously acting on $X$. Let $G$ naturally shift act on $2^{\omega \times G}$, where for any $x \in 2^{\omega \times G}$, $n \in \omega$ and $g,h \in G$, $(h \cdot x)(n,g) = (x)(n,{h^{ - 1}}g)$. Then fixing a clopen basis $\{ U_n \}$, the function $\varphi : X \rightarrow 2^{\omega \times G}$ such that $\varphi (x) = (n,g) \mapsto \chi _{U_n} (g^{-1} \cdot x)$ is a $G$-equivariant homeomorphism onto its image with the subspace topology.
\end{Lemma}
\par
\begin{Remark} \label{embed into 2^wxG and lex orders}
By Lemma \ref{embed into 2^wxG}, we can continuously embed $X$ and the action of $G$ on $X$ $G$-equivariantly into ${2^{\omega  \times G}}$ with its shift action. So without loss of generality let $X$ be a $G$-invariant subspace of ${2^{\omega  \times G}}$. For ${(n,g) \in \omega \times G }$, let ${ < _{(n,g)}}$ and ${ \leq _{(n,g)}}$ be the strict and non-strict $(n,g)$-ary lexicographic (pre)ordering of ${2^{\omega  \times G}}$ respectively. That is, with a suitable injective enumeration $< $ on ${\omega  \times G}$, for any $x,y \in {2^{\omega  \times G}}$,
\[
\begin{aligned}
x <_{(n,g)} y
&\iff
\exists (m,h)\leq(n,g)\,
\Big[
x(m,h)<y(m,h)
\\
&\hspace{3cm}
\&\,\,
\forall (m',h')<(m,h)\,
x(m',h')=y(m',h')
\Big],
\\[6pt]
x \leq_{(n,g)} y
&\iff
x<_{(n,g)}y
\text{  or  }
\forall (m,h)\leq(n,g)\,
x(m,h)=y(m,h).
\end{aligned}
\]
. Therefore, it is immediate that ${ < _{(n,g)}}$ and $\leq _{(n,g)}$ are clopen relations. Note that ${ < _{{\text{lex}}}} = \bigcup\nolimits_{(n,g) \in \omega  \times G} {{ < _{(n,g)}}}$, where $< _{{\text{lex}}}$ is the strict lexicographic order on $2^{\omega \times G}$. Hence $< _{{\text{lex}}}$ is an open relation.
\end{Remark}

A \textbf{boldface pointclass} ${\mathbf{\Gamma }}$ is a class of ordered pairs $(X,A)$ such that $X$ is a topological space, $A \subseteq X$, and ${\mathbf{\Gamma }}$ is closed under continuous preimage. That is, for $(X,A) \in \mathbf{\Gamma }$, if there is a continuous function $f:Y \rightarrow X$ where $Y$ is a topological space, then $(Y,f^{-1}(A)) \in \mathbf{\Gamma }$. If a topological space $X$ is fixed, we write ${\mathbf{\Gamma }} \upharpoonright X: = \{ A:(X,A) \in {\mathbf{\Gamma }}\}$. For example, the Borel pointclass $\mathbb{B}$, the open pointclass ${\mathbf{\Sigma }}_{\mathbf{1}}^{\mathbf{0}}$ and the clopen pointclass ${\mathbf{\Delta }}_{\mathbf{1}}^{\mathbf{0}}$ are all boldface pointclasses. For such ${\mathbf{\Gamma }}$ and a topological space $X$, a function $s : X \rightarrow X$ is a ${\mathbf{\Gamma }}$-\textbf{selector} for $E$ if (1) for any open $U \subseteq X$, $s^{-1}(U) \in {\mathbf{\Gamma }} \upharpoonright X$ and (2) for any $x,y \in X$, $xEy\,\, \Leftrightarrow \,\,xEs(x) = s(y)$. A set $A \in {\mathbf{\Gamma }} \upharpoonright X$ is called a ${\mathbf{\Gamma }}$-\textbf{complete section} for $E$ if for any $x \in X$, ${[x]_E} \cap A \ne \emptyset$. Such $A$ is also called a ${\mathbf{\Gamma }}$-\textbf{transversal} for $E$ if for any $x \in X$, $\left| {{{[x]}_E} \cap A} \right| = 1$.

Fix a boldface pointclass ${\mathbf{\Gamma }}$ for the rest of this section. Let $X,Y$ be topological spaces with equivalence relations $E, F$ on $X,Y$ respectively. Let $f: X \rightarrow Y$. Then (1) $f$ is a ${\mathbf{\Gamma }}$ \textbf{map} if for any open $U \subseteq Y$, $f^{-1}(U) \in {\mathbf{\Gamma }} \upharpoonright X$. (2) $f$ is ${\mathbf{\Gamma }}$\textbf{-reduction}, $f:(X,E){ \leq _{\mathbf{\Gamma }}}(Y,F)$, if $f$ is a ${\mathbf{\Gamma }}$ map and for any $x,y \in X$, $xEy\,\, \Leftrightarrow \,\,f(x)Ff(y)$. (3) $f$ is ${\mathbf{\Gamma }}$\textbf{-embedding}, $f:(X,E){ \sqsubseteq _{\mathbf{\Gamma }}}(Y,F)$, if $f$ is ${\mathbf{\Gamma }}$-reduction and injective. When ${\mathbf{\Gamma }} = \mathbb{B}$, we call $f$ in (1),(2) and (3) \textbf{Borel map}, \textbf{Borel reduction} ($f:(X,E){ \leq _{\mathbf{\mathbb{B} }}}(Y,F)$), \textbf{Borel embedding} ($f:(X,E){ \sqsubseteq _{\mathbf{\mathbb{B} }}}(Y,F)$) respectively. When ${\mathbf{\Gamma }} = {\mathbf{\Sigma }}_{\mathbf{1}}^{\mathbf{0}}$, we call $f$ in (1),(2) and (3) \textbf{continuous map}, \textbf{continuous reduction} ($f:(X,E){ \leq _{c}}(Y,F)$), \textbf{continuous embedding} ($f:(X,E){ \sqsubseteq _{c}}(Y,F)$) respectively. 

The following definition was first introduced in \cite{GJ} when $G = \mathbb{Z}^n$ and was generalized in \cite{SS}.
\begin{Definition}
Let $X$ be a topological space with a group $G$ continuously acting on $X$. Let $E \subseteq X \times X$ and $A \subseteq G$. Then $E$ is $A$\textbf{-clopen} if $E \subseteq E^X_G$ and the set $\{ x \in X:xEg \cdot x\}$ is clopen in $X$ for any $g \in A$.
\end{Definition}

Note that a function, seen as a subset of $X \times X$, can be $A$-clopen as well. If a function is uniformly bounded and $G$-clopen, it is easy to see that it is continuous.

\begin{Lemma}[Scott Schneider, Brandon Seward \cite{SS}, Lemma 3.6] \label{Clopen conti selector}
Let $X$ be a zero dimensional second countable Hausdorff space with a countable discrete group $G$ continuously and freely acting on $X$. Let $E$ be a $G$-clopen uniformly bounded equivalence relation on $X$. Then there is a continuous $G$-clopen selector for $E$.
\end{Lemma}
\begin{proof}
We provide a different proof from \cite{SS}, Lemma 3.6 using Remark \ref{embed into 2^wxG and lex orders}. Continue the argument of Remark \ref{embed into 2^wxG and lex orders}. Let $E$ be uniformly bounded by some finite $K \subseteq G$ containing the identity. Define $f:X \to X$ such that 
\[f(x) = {\text{the}}\,\,{ \leq _{{\text{lex}}}}{\text{-least element of }}{[x]_E}.\]
Then $f$ is a selector for $E$. To see that $f$ is $G$-clopen, it is immediate from the following:
\[
\begin{aligned}
f(x)=g\cdot x
\iff{}&
x E(g\cdot x)
\ \land\
\neg\exists h\in K\,
\bigl(x E(h\cdot x)\land h\cdot x<_{\mathrm{lex}}g\cdot x\bigr),\\[4pt]
f(x)\ne g\cdot x
\iff{}&
\neg x E(g\cdot x)
\ \lor\
\exists h\in K\,
\bigl(x E(h\cdot x)\land h\cdot x<_{\mathrm{lex}}g\cdot x\bigr).
\end{aligned}
\]
Therefore, $f$ is continuous.
\end{proof}

Define the equivalence relation $E_0$ on $2^\omega$ as 
$$x E_0 y \,\, \Leftrightarrow \,\, (\forall^\infty n) \,\, x(n) = y(n).$$
We can also define it analogously on $\omega^\omega$. We will use the underlying space of $E_0$ as $2^\omega$, unless otherwise stated. It is a well known fact that $(\omega^\omega,E_0){ \sqsubseteq _{c}}(2^\omega,E_0)$ (See, e.g., \cite{GJ}, Proposition 1.1).

\begin{Theorem}[Gao, Jackson; see Scott Schneider, Brandon Seward \cite{SS}, Lemma 3.7] \label{conti liminf unif bdd implies conti embed E_0}
Let $X$ be a zero dimensional second countable Hausdorff space with a countable discrete group $G$ continuously and freely acting on $X$. Let $\{ {F_n}\}$ be a sequence of $G$-clopen uniformly bounded equivalence relations on $X$. Then $\lim {\inf _n}{F_n} { \sqsubseteq _c}{E_0}$.
\end{Theorem}

The technique of the proof of Theorem \ref{conti liminf unif bdd implies conti embed E_0} will frequently be used to construct a continuous embedding into $E_0$, by constructing some continuous functions $f_m : X \rightarrow \omega ^ \omega$, $m \in \omega$ (with extra assumptions) such that if $x$ and $y$ are $G$-related, then $f_m(x) = f_m(y)$ for large $m$.

There has also been progress toward removing the freeness assumption. Boykin and Jackson \cite{BJ} proved that every continuous $\mathbb Z$-action on a zero dimensional Polish space has an orbit equivalence relation continuously embeddable into $E_0$. Gao and Jackson subsequently proved that the orbit equivalence relation of the full shift action of $\mathbb Z^n$ on $2^{\mathbb Z^n}$ continuously embeds into $E_0$ in \cite{GJ}. The former used direct marker and coding approach, whereas the latter used reverse induction on the spaces using stabilizer subgroups. In this paper, Theorem \ref{Zd-locally-finite-continuous-embedding} extends this study to continuous actions of groups of the form $\mathbb Z^d\times L$, where $L$ is countable and locally finite, on zero dimensional second countable Hausdorff spaces.

\section{Continuous Hyperfiniteness and Related Notions} 

\subsection{Continuous Weiss Problem}

For a topological space $X$ and a Borel equivalence relation $E$, we say $E$ is (Borel) \textbf{hyperfinite} if there is an increasing sequence of finite Borel equivalence relations on their respective fields, ${\{ R_n\} _n}$, such that $E = \bigcup\nolimits_n {R_n}$. For such ${\{ R_n\} _n}$, define equivalence relations on $X$, $xR{'_n}y\,\, \Leftrightarrow \,\,x R_n y\,\,{\text{or}}\,\,x = y$. Then $R{'_n}$ is a finite Borel equivalence relation on $X$ and $E = \bigcup\nolimits_n {R'_n}$. Hence without loss of generality we can assume all $R_n$ are equivalence relations on $X$. The following is a long-standing problem of Weiss \cite{W}.

\begin{Question} [Weiss] \label{Borel Weiss}
Let $X$ be a standard Borel space. Let $G$ be a countable discrete amenable group Borel acting on $X$. Then is $E_G^X$ hyperfinite?
\end{Question}

By \cite{DJK} (and also see \cite{K2024}, Theorem 8.2), this question is equivalent to the following questions.

\begin{Question} [Borel liminf Problem] \label{Borel liminf Problem}
Let $X$ be a standard Borel space. Let $G$ be a countable discrete amenable group Borel acting on $X$. Then is $E_{G}^X$ liminf of finite Borel equivalence relations?
\end{Question}

\begin{Question} [Borel $\mathbb{Z}$-action Problem] \label{Borel Z-action Problem}
Let $X$ be a standard Borel space. Let $G$ be a countable discrete amenable group Borel acting on $X$. Then does there exist a Borel action of $\mathbb{Z}$ on $X$ such that $E^X_G = E^X_{\mathbb{Z}}$?
\end{Question}

\begin{Question} [Borel Embedding to $E_0$ Problem] \label{Borel Embedding to E_0 Problem}
Let $X$ be a standard Borel space. Let $G$ be a countable discrete amenable group Borel acting on $X$. Then ${E_{{G}}^X{ \sqsubseteq _{\mathbb{B}}{E_0}}}$?
\end{Question}

\begin{Question} [Borel Reduction to $E_0$ Problem] \label{Borel Reduction to E_0 Problem}
Let $X$ be a standard Borel space. Let $G$ be a countable discrete amenable group Borel acting on $X$. Then ${E_{{G}}^X{ \leq _{\mathbb{B}}{E_0}}}$?
\end{Question}

Let us consider these questions in a continuous way. For that, let us consider the continuous analogue of hyperfiniteness as follows.

\begin{Definition}
Let $G$ be a group continuously acting on a space $X$. 
\begin{enumerate}
    \item $E_G^X$ is \textbf{continuously} ($G$-)\textbf{hyperfinite} if and only if there is an increasing sequence ${\{ {R_n}\}_n}$ of finite equivalence relations on their fields such that $\bigcup\nolimits_n {{R_n} = E_G^X}$ and each $R_n$ is $G$-clopen.
    \item $E_G^X$ is \textbf{uniformly finitely continuously} ($G$-)\textbf{hyperfinite} if and only if there is a sequence ${\{ {R_n}\}_n}$ witnessing $E_G^X$ being continuously $G$-hyperfinite and each $R_n$ is uniformly finite.
    \item $E_G^X$ is \textbf{uniformly boundedly continuously} ($G$-)\textbf{hyperfinite} if and only if there is a sequence ${\{ {R_n}\}_n}$ witnessing $E_G^X$ being continuously $G$-hyperfinite and each $R_n$ is uniformly bounded.
    \item $E_G^X$ is \textbf{continuously} ($G$-)\textbf{liminf} if and only if there is a sequence ${\{ {R_n}\}_n}$ of finite equivalence relations on their fields such that $\liminf_n R_n  = E_G^X$ and each $R_n$ is $G$-clopen.
    \item $E_G^X$ is \textbf{uniformly finitely continuously} ($G$-)\textbf{liminf} if and only if there is a sequence ${\{ {R_n}\}_n}$ witnessing $E_G^X$ being continuously $G$-liminf and each $R_n$ is uniformly finite.
    \item $E_G^X$ is \textbf{uniformly boundedly continuously} ($G$-)\textbf{liminf} if and only if there is a sequence ${\{ {R_n}\}_n}$ witnessing $E_G^X$ being continuously $G$-liminf and each $R_n$ is uniformly bounded.
\end{enumerate}
\end{Definition}

Using this definition, we can raise the following questions.

\begin{Question} [Continuous Weiss] \label{Continuous Weiss}
Let $X$ be a zero dimensional second countable Hausdorff space. Let $G$ be a countable discrete amenable group continuously acting on $X$. Then is $E_{G}^X$ continuously $G$-hyperfinite?
\end{Question}

\begin{Question} [Continuous liminf Problem] \label{Continuous liminf Problem}
Let $X$ be a zero dimensional second countable Hausdorff space. Let $G$ be a countable discrete amenable group continuously acting on $X$. Then is $E_{G}^X$ continuously liminf?
\end{Question}

\begin{Question} [Continuous $\mathbb{Z}$-action Problem] \label{Continuous Z-action Problem}
Let $X$ be a zero dimensional second countable Hausdorff space. Let $G$ be a countable discrete amenable group continuously acting on $X$. Then does there exist a continuous action of $\mathbb{Z}$ on $X$ such that $E^X_G = E^X_{\mathbb{Z}}$?
\end{Question}

\begin{Question} [Continuous Embedding to $E_0$ Problem] \label{Continuous Embedding to E_0 Problem}
Let $X$ be a zero dimensional second countable Hausdorff space. Let $G$ be a countable discrete amenable group continuously acting on $X$. Then ${E_{{G}}^X{ \sqsubseteq _{c}{E_0}}}$?
\end{Question}

\begin{Question} [Continuous Reduction to $E_0$ Problem] \label{Continuous Reduction to E_0 Problem}
Let $X$ be a zero dimensional second countable Hausdorff space. Let $G$ be a countable discrete amenable group continuously acting on $X$. Then ${E_{{G}}^X{ \leq _{c}{E_0}}}$?
\end{Question}

Note that \ref{Continuous Weiss} $\implies$ \ref{Continuous liminf Problem} $\implies$ \ref{Continuous Embedding to E_0 Problem} $\implies$ \ref{Continuous Reduction to E_0 Problem}, where the second $\implies$ comes from Theorem \ref{G-liminffin implies conti embed E0}. For the case when \ref{Continuous Weiss} is true or false, see Section \ref{examples-for-2.7}. $\ref{Continuous liminf Problem}$ is true when the action is free and $G$ is the increasing union of subgroups with its continuous asymptotic dimensions being finite, as we'll see in Theorem \ref{incr conti asym implies conti liminf}. $\ref{Continuous liminf Problem}$ is false when $G$ has an element of infinite order and $G$ shift acts on $X = 2^G$, as we will see in Theorem \ref{G shift action not conti liminf}. Note that \ref{Continuous Embedding to E_0 Problem} is true when $G = \mathbb{Z}^n \times L$ where $L$ is a countable  locally finite group, as is proven in Theorem \ref{Zd-locally-finite-continuous-embedding}. The proof of this theorem is inspired by the proof of \cite{GJ}, Theorem 9.1 that the shift action of $\mathbb{Z}^n$ on $X = 2^{\mathbb{Z}^n}$ continuously embeds into $E_0$. Hence in particular, \ref{Continuous Z-action Problem} $\implies$ \ref{Continuous Embedding to E_0 Problem}. Meanwhile, Giordano, Matui, Putnam and Skau proved in \cite{GMPS2010}, using AF (approximately finite) equivalence relations and the absorption theorem, that \ref{Continuous Z-action Problem} is true when $\mathbb{Z}^n$ continuously, freely and minimally acts on a perfect zero dimensional compact metrizable space, where an action is minimal when the closure of the orbit of $x$ is the whole $X$ for any $x \in X$. 

\begin{Question}[Continuous Automorphism Problem]
Can we remove the minimality condition of the result of Giordano, Matui, Putnam and Skau in \cite{GMPS2010}? In otherwords, For $\mathbb{Z}^n$ continuously acting on a Cantor space $X$, can there be a continuous $\mathbb{Z}$ action on $X$ such that $E^X_{\mathbb{Z}^n} = E^X_{\mathbb{Z}}$?
\end{Question}

\begin{Question}
Is Question \ref{Continuous Reduction to E_0 Problem} equivalent to Question \ref{Continuous Embedding to E_0 Problem}?
\end{Question}

\begin{Proposition}
Let $X$ be a Hausdorff space with a countable discrete group $G$ continuously acting on $X$. Let $E$ be a $G$-clopen equivalence relation on $X$. Then the following are equivalent:
\begin{itemize}
    \item there is a clopen transversal for $E$.
    \item there is a continuous $G$-clopen selector for $E$.
\end{itemize}
\end{Proposition}

\begin{proof}
If there is a clopen transversal $T$ for $E$, enumerate $G = \{ g_0, g_1, g_2, \cdots \}$ and define $n(x) = \min\{ n \in \omega : x E g_n \cdot x \,\, \& \,\, g_n \cdot x \in T \}$. Then $n(\cdot)$ is continuous. Let $s:X \rightarrow X$ be such that $s(x) = g_{n(x)} \cdot x$. Then for an open set $U$ of $X$, $s(x) \in U \,\, \Leftrightarrow \exists n \,\, n = n(x) \,\, \& \,\, g_n \cdot x \in U$. Therefore, $s$ is continuous and since $s(x) = y \Leftrightarrow xEy \,\, \& \,\, y \in T$, $s$ is $G$-clopen as well.
Conversely, if $s$ is given as a $G$-clopen continuous selector for $E$, ${\text{ran}}(s) = \{ x : s(x) = x \}$ so that ${\text{ran}}(s)$ is a clopen transversal for $E$.
\end{proof}

The following was proved in \cite{CJMST}, Lemma 10.1, but it is also not hard to verify.

\begin{Proposition} \label{free unif fin implies clopen}
Let $X$ be a zero dimensional second countable Hausdorff space with a countable discrete group $G$ continuously and freely acting on $X$ and let $V \subseteq X$ be clopen. Then for any finite $B \subseteq G$ containing the identity, if ${\mathfrak{F}_B}(V)$ is uniformly finite, then  ${\mathfrak{F}_B}(V)$ is $G$-clopen.
\end{Proposition}

\subsection{Some Examples for \ref{Continuous Weiss}} \label{examples-for-2.7}

\begin{Proposition}
\label{compact-continuous-hyperfiniteness}
Let $X$ be a compact Hausdorff space with a finitely
generated discrete group $G$ continuously acting on $X$.
Then the following are equivalent:
\begin{enumerate}
    \item \label{compact-continuous-hyperfiniteness-1} $E_G^X$ is continuously $G$-hyperfinite.
    \item \label{compact-continuous-hyperfiniteness-2} $E_G^X$ is finite.
\end{enumerate}
\end{Proposition}

\begin{proof}
To show $(\ref{compact-continuous-hyperfiniteness-1})$ implies $(\ref{compact-continuous-hyperfiniteness-2})$, let $E_G^X$ be continuously $G$-hyperfinite. Let $\{R_n\}_{n\in\omega}$ be an increasing sequence of finite $G$-clopen equivalence relations on their fields such that $E_G^X=\bigcup_{n\in\omega}R_n$. Fix a finite generating set $S$ of $G$ containing the identity. For each $n\in\omega$, define $U_n= \bigcap_{s\in S} \{x\in X:xR_n(s\cdot x)\}$. Since $R_n$ is $G$-clopen and $S$ is finite, $U_n$ is clopen in $X$. Moreover, since $\{R_n\}_{n\in\omega}$ is increasing, $U_n\subseteq U_{n+1}$ for every $n\in\omega$.

We claim that
\[
X=\bigcup_{n\in\omega}U_n.
\]
Indeed, let $x\in X$. For each $s\in S$, $xE_G^X(s\cdot x)$, so there is $n_s\in\omega$ such that $xR_{n_s}(s\cdot x)$. Since $S$ is finite, choosing
\[
n=\max\{n_s:s\in S\}
\]
gives $x\in U_n$. This proves the claim.

Since $X$ is compact and $\{U_n\}_{n\in\omega}$ is an increasing open cover of $X$, there exists $N\in\omega$ such that $U_N=X$. Hence, for every $x\in X$ and every $s\in S$, $xR_N(s\cdot x)$. Since $S$ generates $G$ and $R_N$ is an equivalence relation, it follows that $xR_N(g\cdot x)$ for every $x\in X$ and $g\in G$. Therefore, $E_G^X=R_N$. 

Conversely, if $E^X_G$ is finite, it is $G$-clopen as $\{x\in X:xE_G^X(g\cdot x)\}=X$ for every $g \in G$. Since $E^X_G$ is an increasing union of itself, it is continuously hyperfinite.
\end{proof}

\begin{Example}
Let $G$ be a finitely generated infinite group shift acting on $2^G$. Then $E^{2^G}_G$ is not finite. (Consider elements $\{ \mathbf{1}_{\{ g \}} : g \in G\}$, where $\mathbf{1}_{\{ g \}}$ is $0$ everywhere except at $g$ with the value $1$. Then if $h \ne g \in G$, $\mathbf{1}_{\{ h \}} \ne \mathbf{1}_{\{ g \}}$ but the set $\{ \mathbf{1}_{\{ g \}} : g \in G\}$ is an orbit of this action.) Therefore, by Proposition \ref{compact-continuous-hyperfiniteness}, $E^{2^G}_G$ is not continuously hyperfinite.
\end{Example}

\begin{Proposition}
\label{locally-finite-continuous-hyperfiniteness}
Let $X$ be a Hausdorff space with a countable locally finite discrete group $G$ continuously and freely acting on $X$.
Then $E_G^X$ is uniformly boundedly continuously $G$-hyperfinite.
\end{Proposition}

\begin{proof}
Since $G$ is countable and locally finite, there is an increasing sequence of finite subgroups $\{G_n\}_{n\in\omega}$ of $G$ such that $G=\bigcup_{n\in\omega}G_n$. For each $n\in\omega$, let $R_n=E_{G_n}^X$. Then $R_n$ is a uniformly bounded equivalence relation on $X$, bounded by $G_n$. To show that $R_n$ is $G$-clopen, fix $g\in G$. Since the action is free, for any $x\in X$,
\[
xR_n(g\cdot x) \iff (\exists h\in G_n)\ h\cdot x=g\cdot x \iff g\in G_n.
\]
Therefore,
\[
\{x\in X:xR_n(g\cdot x)\}
=
\begin{cases}
X,&g\in G_n\\
\emptyset,&g\notin G_n
\end{cases}
.
\]
Hence $R_n$ is $G$-clopen.

Moreover, since $G_n\subseteq G_{n+1}$, $R_n\subseteq R_{n+1}$.  Thus $\{R_n\}_{n\in\omega}$ witnesses that $E_G^X$
is uniformly boundedly continuously $G$-hyperfinite.
\end{proof}

\begin{Example}
\label{locally-finite-Cantor-action}
Let $G=\bigoplus_{n\in\omega}\mathbb{Z}/2\mathbb{Z}$ and let $X=2^\omega$ be Cantor space. We identify $G$ with the group of finitely supported elements of $2^\omega$ under coordinatewise addition modulo $2$. Define an action of $G$ on $X$ by
\[
(g\cdot x)(n)=g(n)+x(n)\pmod 2
\]
for $g\in G$, $x\in X$, and $n\in\omega$. Clearly, this action is continuous and free. Moreover, $G$ is countable and locally finite. Therefore, by Proposition \ref{locally-finite-continuous-hyperfiniteness}, $E^X_G$ is uniformly boundedly continuously hyperfinite.
\end{Example}

\subsection{\ref{Continuous liminf Problem} is sometimes false}

\begin{Theorem} \label{G shift action not conti liminf}
Let $G$ be a countably infinite discrete group, having an element of infinite order. If $G$ shift acts on $2^G$, then there is no $G$-clopen finite equivalence relation $E$ on its field such that ${\mathbf{1}} \in \textup{Field}(E)$.
\end{Theorem}
\begin{proof}
Let $a \in G$ be of infinite order. Define $\delta \in 2^G$ such that 
\[
\delta (g) =
\begin{cases}
  0 & (\text{if } \exists n \in \mathbb{N}, \, g = a^{-n}) \\
  1 & (\text{otherwise})
\end{cases}
.
\]
Note that for any $n \in \mathbb{N}$, $a^{-n} \cdot \delta \ne \delta$.

Suppose there is such $E$. 
Define the partial interior of $E$ with respect to $a$ as 
\[I: = \{ x \in {\text{Field}}({E}):x{E}a \cdot x\}. \]
Note that $g \cdot {\mathbf{1}} = {\mathbf{1}}$ for any $g \in G$, so that ${\mathbf{1}} \in I$. Hence $I$ is nonempty and since ${\text{Field}}({E})$ is clopen in $2^G$, $I$ is clopen in $2^G$. Since any nonempty clopen subset of $2^G$ is a finite disjoint union of basic open sets, we can fix a finite $A \subseteq G$ such that for any $s: A \rightarrow 2$, either $N_s \subseteq I$ or $N_s \subseteq I^c$. Since ${\mathbf{1}} \in I$, $N_{\bar 1} \subseteq I$, where $\bar 1:A \to 2$ such that $\bar 1(x) = 1$ for all $x \in A$. Also  $A$ is finite so there is $m \in \mathbb{N}$ such that $A \cap \{ {a^{ - m}},{a^{ - m - 1}},{a^{ - m - 2}}, \cdots \}  = \emptyset$. Hence for any $n \geq m$, $({a^{n}}A) \cap \{ {a^{ - 1}},{a^{ - 2}},{a^{ - 3}}, \cdots \}  = \emptyset$ so that $\delta = 1$ on ${a^{n}}A$. This is equivalent to $a^{-n} \cdot \delta = 1$ on $A$ so that $a^{-n} \cdot \delta \in N_{\bar 1} \subseteq I$. Hence $\{ {a^{ - n}} \cdot \delta:n \geq m\}  \subseteq {[a^{-m} \cdot \delta ]_{{E}}}$ so that ${[a^{-m} \cdot \delta ]_{{E}}}$ is infinite, which is a contradiction.
\end{proof}

\begin{Corollary} 
Let $G$ be a countably infinite discrete group, having an element of infinite order. If $G$ shift acts on $2^G$, then $E^{2^G}_G$ is not continuously liminf.
\end{Corollary}

This justifies the orthogonality/fractalization method introduced in \cite{GJ} to prove \ref{Continuous Embedding to E_0 Problem} for $G = \mathbb{Z}^n$. In other words, increasing the \textbf{hyperfinite complexity} might be critical in dealing with continuous embedding to $E_0$ problem.

\begin{Question}
Can we improve Theorem \ref{G shift action not conti liminf} to all countably infinite discrete groups?
\end{Question}

\subsection{\ref{Continuous liminf Problem} implies \ref{Continuous Embedding to E_0 Problem}}

\begin{Theorem} \label{G-liminffin implies conti embed E0}
Let $X$ be a zero dimensional second countable Hausdorff space with a countable discrete group $G$ continuously acting on $X$. Then if $E_G^X$ is continuously liminf, $E_G^X{ \sqsubseteq _c}{E_0}$.
\end{Theorem}
\begin{proof}
Let ${\{ {R_n}\}_n}$ be a sequence of $G$-clopen finite equivalence relations on their fields such that $\liminf_n{R_n} = E_G^X$.
Injectively enumerate $G: = \{ {g_0},{g_1},{g_2}, \cdots \}$, where ${g_0}$ is the identity element of $G$. 
By Remark \ref{embed into 2^wxG and lex orders}, without loss of generality $X$ is a $G$-invariant subspace of ${2^{\omega  \times G}}$ and for ${(n,g) \in \omega \times G }$, let ${ \leq _{(n,g)}}$ be the (non-strict) $(n,g)$-ary lexicographic ordering of ${2^{\omega  \times G}}$. Injectively enumerate as ${\{ { \leq _k}\} _{k }} : = \{ { \leq _{(n,g)}}:(n,g) \in \omega  \times G\}$. 
\par 
Recursively define the sequences of functions ${f_{m,n}}:X \to X$, ${g_{m,n}}:X \to G$, $m \geq n$ as follows. 
\par 
$\begin{cases}
  {{g_{0,0}}(x): = {g_0} = {1_G}}, \\ 
  {{f_{0,0}}(x): = {g_{0,0}}(x) \cdot x = x}, 
\end{cases}$
\par 
$\vdots$
\par 
$\begin{cases}
  {{g_{m,0}}(x): = 
      \begin{cases}
          \min \{{g_i}:i \leq m,\,\,x(\bigcap\nolimits_{l = 0}^m {R_l}){g_i} \cdot x,\,\,\forall j \leq m\,\, \\
          \hspace{1cm} {\text{if}}\,\,x(\bigcap\nolimits_{l = 0}^m {R_l}){g_j} \cdot x\,\, \Rightarrow \,\,{g_i} \cdot x{ \leq _m}{g_j} \cdot x\} \,\, \textup{(if such exists)}\\
          1_G \,\,\,\,\, \textup{(otherwise)}\\
      \end{cases},
       }
       \\
  {{f_{m,0}}(x): = {g_{m,0}}(x) \cdot x}, 
\end{cases}$
\par
$\vdots$
\par
$\begin{cases}
  {{g_{m,n}}(x): = 
      \begin{cases}
          \min \{{g_i}:i \leq m,\,\,{f_{m,n-1}}(x) (\bigcap\nolimits_{l = n}^m {R_l}){g_i} \cdot {f_{m,n-1}}(x), \forall j \leq m \\ 
          \,\,\,\,\,\,\,{\text{if}}\,\,{f_{m,n-1}}(x) (\bigcap\nolimits_{l = n}^m {R_l}){g_j} \cdot {f_{m,n-1}}(x)\,\, \Rightarrow \,\, \\
          \hspace{1.5cm}  {g_i} \cdot {f_{m,n-1}}(x) { \leq _m}{g_j} \cdot  {f_{m,n-1}}(x)\} \,\, \textup{(if such exists)} \\
          1_G \,\,\,\,\, \textup{(otherwise)}\\
      \end{cases},
       }
       \\
  {{f_{m,n}}(x): = {g_{m,n}}(x) \cdot {f_{m,n-1}}(x)},
\end{cases}$
\par
$\vdots$
\par \noindent
. It is easy to see that $\bigcap\nolimits_{l = n}^m {R_l}$ is a $G$-clopen finite equivalence relation and so by using induction all the $f_{m,n}$ and $g_{m,n}$ are continuous.
\begin{WTS}\label{G-liminffin implies conti embed E0 WTS1}
Fix $n$ and let $m$ be large. Then for $i \in n+1$, $f_{m,i}(x)$ is eventually constant as the lexicographically least element of the $\bigcap_{l=i}^m R_l$-class containing $x$ and $x$ is $\bigcap_{l=0}^m R_l$, $\bigcap_{l=1}^m R_l$, $\cdots$, $\bigcap_{l=i}^m R_l$-related to $f_{m,0}(x)$, $f_{m,1}(x)$, $\cdots$, $f_{m,i}(x)$ respectively.
\end{WTS}
\begin{proof}[Proof of WTS \ref{G-liminffin implies conti embed E0 WTS1}]
Since $\{ \bigcap_{l=0}^m R_l \}_m$ as a sequence of finite equivalence relations is decreasing, $[x]_{\bigcap_{l=0}^m R_l}$ is finite and decreases, and its size eventually becomes a fixed number, $m'$, as $m$ is large. Let $\{ g_{i_1}, g_{i_2}, \cdots, g_{i_{m'}} \} \cdot x$ be the eventual class of $[x]_{\bigcap_{l=0}^m R_l}$ for large $m$. Therefore for such large $m$, $g_{m,0}(x)$ is constant. Since $f_{m,0}(x) = g_{m,0}(x) \cdot x$, $f_{m,0}(x)$ is constant as the lexicographically least element of $[x]_{\bigcap_{l=0}^m R_l}$. Note that $x$ and $f_{m,0}(x)$ are $\bigcap_{l=0}^m R_l$-related.

Assume for large $m$, $g_{m,0}(x)$, $g_{m,1}(x)$, $\cdots$, $g_{m,n-1}(x)$ are constant so that $f_{m,0}(x)$, $f_{m,1}(x)$, $\cdots$, $f_{m,n-1}(x)$ are the lexicographically least elements of 
$$[x]_{\bigcap_{l=0}^m R_l}, [x]_{\bigcap_{l=1}^m R_l}, \cdots, [x]_{\bigcap_{l=n-1}^m R_l}$$
respectively. Also, these are $\bigcap_{l=0}^m R_l$, $\bigcap_{l=1}^m R_l$, $\cdots$, $\bigcap_{l=n-1}^m R_l$-related to $x$ respectively. Take $m$ larger so that $[f_{m,n-1}(x)]_{\bigcap_{l=n}^m R_l}$ is constant. Then $g_{m,n}(x)$ is constant and $f_{m,n}(x) = g_{m,n}(x) \cdot f_{m,n-1}(x)$ is the lexicographically least element of $[f_{m,n-1}(x)]_{\bigcap_{l=n}^m R_l}$. Since $x$ is $\bigcap_{l=n}^m R_l$-related to $f_{m,0}(x)$, $f_{m,1}(x)$, $\cdots$, $f_{m,n-1}(x)$, $[f_{m,n-1}(x)]_{\bigcap_{l=n}^m R_l} = [x]_{\bigcap_{l=n}^m R_l}$. 
\end{proof}
{\sloppy  \par}

 Recursively define a reasonably fast growing sequence of natural numbers ${m_0} <  < {m_1} <  < {m_2} <  <  \cdots \, <  < {m_n} <  <  \cdots$ as follows. Let ${m_0}: = 0$, and 
 \begin{multline*}
    {m_{n + 1}} = n + \min \{ m \in \omega :{m_n} \leq m\,\,\& \\
    \,\,{((G \upharpoonright (n + 2)) \cup {(G \upharpoonright (n + 2))^{ - 1}})^{n + \sum\nolimits_{k = 0}^{n + 1} {2k + 1} }} (G \upharpoonright {(m_n + 1)}) \subseteq G \upharpoonright (m+1)\}.
\end{multline*}
Note that $\mathop {\lim }\limits_{n \to \infty } {m_n} = \infty$. Let ${W_n} = ({m_n} + 1) \times (G \upharpoonright ({m_n} + 1))$. 
 
For $n \geq 0$ let $f_n := f_{n,n}$ and for $n \geq 1$ define $g_n : X \rightarrow G$ such that 
\[
g_n(x)=
\bigl(g_{n,n}(x)\cdots g_{n,0}(x)\bigr)
\bigl(g_{n-1,n-1}(x)\cdots g_{n-1,0}(x)\bigr)^{-1}
.
\]
Then $f_{n+1}(x) = g_{n+1}(x) \cdot f_n(x)$ and $f_n$, $g_n$ are continuous. 
\par
Let $f:X \to \omega^\omega$ be the function such that 
\begin{multline*}
f(x) = \langle {f_1}(x) \upharpoonright W_1 , g_1(x) {\rangle ^\frown }\langle {f_2}(x) \upharpoonright W_2 , g_2(x) {\rangle ^\frown } 
\langle {f_3}(x) \upharpoonright W_3 , g_3(x) {\rangle ^\frown } \cdots .
\end{multline*}
Then $f$ is continuous. Now it remains to prove that this $f$ is an embedding from $(X,E_G^X)$ to $({}^\omega \omega ,{E_0})$. Fix $x,y \in X$.
\par
Assume $x E_G^X y$. Then there is $N_1 \geq 1$ such that $x(\bigcap\nolimits_{l = {N_1}}^\infty  {R_l} )y$. Let $m > N_1$. Since $x$ and $y$ are $(\bigcap\nolimits_{l = {N_1}}^m {R_l})$-related to ${f_{m,N_1 -1}}(x)$ and ${f_{m,N_1 -1}}(y)$ respectively, we have that ${f_{m,N_1 -1}}(x)$ and ${f_{m,N_1 -1}}(y)$ are $(\bigcap\nolimits_{l = {N_1}}^m {R_l})$-related. Since ${\{ {f_{m,N_1}}(x)\} _m}$ and ${\{ {f_{m,N_1}}(y)\} _m}$ are eventually constant with value as the lexicographically least element of ${[{f_{m,{N_1} - 1}}(x)]_{\bigcap\nolimits_{l = {N_1}}^m {{{R}_l}} }} = {[{f_{m,{N_1} - 1}}(y)]_{\bigcap\nolimits_{l = {N_1}}^m {{{R}_l}} }}$, ${f_{m,N_1}}(x) = {f_{m,N_1}}(y)$ for large $m$. Hence ${f_m}(x) = {f_m}(y)$ and ${g_m}(x) = {g_m}(y)$ for large $m$ and this proves $f(x){E_0}f(y)$.
\par
Now assume $f(x){E_0}f(y)$. Then there is an $N_1$ such that for any $m \geq {N_1}$, ${f_m}(x) \upharpoonright W_m = {f_m}(y) \upharpoonright W_m$ and $g_m(x) = g_m(y)$. Then take ${N_2} \geq {N_1}$ large so that ${\{ {f_{m,{N_1}}}(x)\} _{m \geq {N_2}}}$, ${\{ {f_{m,{N_1}}}(y)\} _{m \geq {N_2}}}$ are constant sequences. Hence we can write $k(x): = {f_{m,{N_1}}}(x)$, $k(y): = {f_{m,{N_1}}}(y)$ for any $m \geq {N_2}$. Take 
$$g',g'' \in {(G \upharpoonright ({N_2} + 1))^{{N_2} - {N_1}}}$$
such that $g' \cdot k(x) = {f_{N_2}}(x)$ and $g'' \cdot k(y) = {f_{N_2}}(y)$. Then for any $n \geq {N_2}$ and $(i,g) \in W_n$,
\begin{equation}
\begin{split}
    k(x)(i,g) &= ({({g_{n + 1}}(x){g_n}(x) \cdots {g_{{N_2} + 1}}(x)g')^{ - 1}} \cdot {f_{n + 1}}(x))(i,g) \\
              &= {f_{n + 1}}(x)((i,({g_{n + 1}}(x){g_n}(x) \cdots {g_{{N_2} + 1}}(x)g')g)) \\
              &= {f_{n + 1}}(y)((i,({g_{n + 1}}(y){g_n}(y) \cdots {g_{{N_2} + 1}}(y)g')g)) \\
              &= ({({g_{n + 1}}(y){g_n}(y) \cdots {g_{{N_2} + 1}}(y)g')^{ - 1}} \cdot {f_{n + 1}}(y))(i,g) \\
              &= ({g'}^{-1}g'' \cdot k(y))(i,g)
\end{split}
\end{equation}
 so that $k(x) = {g'}^{-1}g'' \cdot k(y)$. Since $k(x)$, $k(y)$ are $G$-related, $xE^X_Gy$.
\par
Finally, assume $f(x) = f(y)$. Then for any $n \in \mathbb{N}$, ${f_n}(x) \upharpoonright W_n = {f_n}(y) \upharpoonright W_n$ and $g_n(x) = g_n(y)$. Then for any $n \geq 1$ and $(i,g) \in W_{n-1}$,
\begin{equation}
\begin{split}
    x(i,g) &= ({({g_n}(x){g_{n-1}}(x) \cdots {g_{1}}(x))^{ - 1}} \cdot f_n(x))(i,g) \\
              &= {f_n}(x)(i,{g_{n}}(x){g_{n-1}}(x) \cdots {g_1}(x)g) \\
              &= {f_n}(y)(i,{g_{n}}(y){g_{n-1}}(y) \cdots {g_1}(y)g) \\
              &= ({({g_n}(y){g_{n-1}}(y) \cdots {g_{1}}(y))^{ - 1}} \cdot f_n(y))(i,g) \\
              &= y(i,g).
\end{split}
\end{equation} 
This completes the proof.
\end{proof}

We will see later that one can also use Lemma \ref{unif-bdd-conti-map-implies-continuous-embedding-into-E0} to construct a continuous embedding.

\subsection{Continuous toast structures}

\begin{Definition}
Let a group $G$ act on a topological space $X$ and let $x \in X$. Then $x$ is hyperaperiodic iff $\overline {[x]}  \subseteq F(X)$.
\end{Definition}

Note that if $X$ is compact, then $\overline {[x]}$ is compact as well. If $X$ is Hausdorff and  the group action is continuous, $\overline {[x]}$ is invariant under group action.

\begin{Definition} \label{Definition of toast}
Let $G$ be a finitely generated group with a finite generating set $S$ without identity acting on a topological space $X$.
\begin{itemize}
    \item $\{ {T_n}\}$ is an (unlayered) toast on $X$ iff 
    \begin{enumerate}
        \item For any $n$, $T_n$ is a finite equivalence relation on its field and ${T_n} \subseteq E^X_G$,
        \item $\bigcup\limits_{n \in \omega } {{\textup{Field(}}{T_n}{\textup{)}}}  = X$,
        \item (hit or miss property) For any $n < m$, $T_n$-class $C$ and $T_m$-class $C'$, either $C$ and $C'$ are disjoint or $C \subseteq C'$,
        \item \label{Definition of toast-4} For any $n \in \omega$ and $T_n$-class $C$, there is $m > n$ and a $T_m$-class $C'$ such that $C \subseteq C'\backslash \partial C'$.
    \end{enumerate}
    \item For a toast $\{ {T_n}\}$ on $X$, 
     \begin{itemize}
         \item $\{ {T_n}\}$ is layered iff for any $n \in \omega$ and $T_n$-class $C$, there is a $T_{n+1}$-class $C'$ such that $C \subseteq C'\backslash \partial C'$.
         \item $\{ {T_n}\}$ is a crusted toast on $X$ iff for $n < m$, $T_n$-class $C$ and $T_m$-class $C'$, either $B_{\rho_S}(C;2) \subseteq C'$ or $\rho_S(C,C') \geq 3$.
         \item $\{ {T_n}\}$ is weak iff $\{ {T_n}\}$ is an unlayered toast without holding  (\ref{Definition of toast-4}).
         \item $\{ {T_n}\}$ is uniformly bounded iff each $T_n$ is uniformly bounded.
         \item $\{ {T_n}\}$ is Borel iff for any $n \in \omega$, $T_n$ is a Borel subset of $X \times X$.
         \item $\{ {T_n}\}$ is ($G$-)continuous iff for any $n \in \omega$, $T_n$ is $G$-clopen in $X$.
    \end{itemize}
\end{itemize}
\end{Definition}

The following is a generalization of the result in \cite{GJKS}, Theorem 1.3.2.

\begin{Lemma} \label{no conti toast on shift}
Let $G$ be a finitely generated infinite group shift acting on $2^G$. Then there is no continuous toast on $F(2^G)$.
\end{Lemma}

This raises the natural question.

\begin{Question}
Let $G$ be a finitely generated group shift acting on $2^G$. Then is there a countable $G$-invariant $G_\delta$ cover $\mathcal{B}$ of $2^G$ such that any $B \in \mathcal{B}$ admits a continuous toast?
\end{Question}

Also, modifying the proof of \ref{no conti toast on shift} we get a stronger result.

\begin{Lemma} \label{finitely generated continuous hyperaperiodic element not G-hyp}
Let $G$ be a finitely generated countably infinite discrete group continuously acting on a zero dimensional second countable compact Hausdorff space $X$. If there is a hyperaperiodic element, then there is no continuous toast on $X$.
\end{Lemma}

\begin{proof}
Fix a finite symmetric generating set $S$ not containing the identity for $G$. Let ${x_0} \in X$ be a hyperaperiodic element. Suppose there exists a sequence ${\{ {R_n}\} _{n \in \omega }}$ of $G$-clopen finite equivalence relations on their fields witnessing $G$-continuous toast on $X$. Define a function $f:\overline {[{x_0}]}  \to \omega$ such that 
\[f(x) = \min \{ n \in \omega :{\text{there is an }}{R_n}{\text{-class }}C{\text{ such that }}x \in C\backslash \partial C\}. \]
Then $f$ is well-defined. ($x \in X = \bigcup\limits_{n \in \omega } {{\textup{Field(}}{R_n}{\textup{)}}}$ so there is $n'$ and an $R_{n'}$-class $C'$ such that $x \in C'$. Take $n'' > n'$ and an $R_{n''}$-class $C''$ so that $x \in C' \subseteq C'' \setminus \partial C''$.)

Also it is easy to see that, by using $G$-clopenness of $R_n$, $f$ is continuous. Since $\overline {[{x_0}]}$ is compact, ${\text{ran(}}f{\text{)}}$ is finite. Let $n_0$ be the maximum value of $f$ and let $f({y_0}) = {n_0}$. Let $C$ be an $R_{n_0}$-class such that ${y_0} \in C\backslash \partial C$. Since ${y_0} \in \overline {[{x_0}]}  \subseteq F(X)$, $C = {[{y_0}]_{{R_{{n_0}}}}} \subseteq [ y_0 ] \subseteq \overline {[{x_0}]} \subseteq F(X)$. Since $R_{n_0}$ is a finite equivalence relation and $G$ is infinite, $\partial C$ is non-empty. Let ${y_1} \in \partial C$. Then $n_1 := f({y_1}) < {n_0}$ by the maximality of $n_0$. Let $C'$ be the $R_{n_1}$-class such that $y_1 \in C' \setminus \partial C'$. By the hit or miss property, $C' \subseteq C$ so that $y_1 \in C \setminus \partial C$, which is a contradiction.
\end{proof}

\subsection{Continuous Asymptotic Dimension}

We define the continuous analogue of Borel asymptotic dimension and Borel asymptotic separation index introduced in \cite{CJMST}. It is initially introduced as the strong dynamic asymptotic dimension in \cite{CJMST}, focusing more on the structure of associated $C^*$-algebras.

\begin{Definition} Let $X$ be a topological space and $G$ a group. Let $d \in \omega$.
\noindent 
\begin{itemize}
    \item If $G$ acts on $X$, the \textbf{standard asymptotic dimension} of $X$ is $ \leq d$ (or ${\textup{asdi}}{{\textup{m}}}{\textup{(}}G \curvearrowright X{\textup{)}} \leq d$) if for any finite $A \subseteq G$ containing the identity, there is a cover $\{ {V_0},{V_1}, \cdots ,{V_d}\}$ of $X$ such that for any $i \in d+1$, ${\mathfrak{F}_A}({V_i})$ is uniformly finite. 
    \item If $G$ continuously acts on $X$, the ($G$-)\textbf{continuous asymptotic dimension} of $X$ is $ \leq d$ (or ${\textup{asdi}}{{\textup{m}}_c}{\textup{(}}G \curvearrowright X{\textup{)}} \leq d$) if for any finite $A \subseteq G$ containing the identity, there is a clopen cover $\{ {V_0},{V_1}, \cdots ,{V_d}\}$ of $X$ such that for any $i \in d+1$, ${\mathfrak{F}_A}({V_i})$ is $G$-clopen uniformly finite. 
    \item If $G$ Borel acts on $X$, the \textbf{Borel asymptotic dimension} of $X$ is $ \leq d$ (or ${\textup{asdi}}{{\textup{m}}_{\mathbb{B}}}{\textup{(}}G \curvearrowright X{\textup{)}} \leq d$) if for any finite $A \subseteq G$ containing the identity, there is a Borel cover $\{ {V_0},{V_1}, \cdots ,{V_d}\}$ of $X$ such that for any $i \in d+1$, ${\mathfrak{F}_A}({V_i})$ is Borel uniformly finite.
    \item If $G$ acts on $X$, the \textbf{standard asymptotic separation index} of $X$ is $ \leq d$ (or ${\textup{asi}}{\textup{(}}G \curvearrowright X{\textup{)}} \leq d$) if for any finite $A \subseteq G$ containing the identity, there is a cover $\{ {V_0},{V_1}, \cdots ,{V_d}\}$ of $X$ such that for any $i \in d+1$, ${\mathfrak{F}_A}({V_i})$ is finite. 
    \item If $G$ continuously acts on $X$, the ($G$-)\textbf{continuous asymptotic separation index} of $X$ is $ \leq d$ (or ${{\textup{asi}}_c}{\textup{(}}G \curvearrowright X{\textup{)}} \leq d$) if for any finite $A \subseteq G$ containing the identity, there is a clopen cover $\{ {V_0},{V_1}, \cdots ,{V_d}\}$ of $X$ such that for any $i \in d+1$, ${\mathfrak{F}_A}({V_i})$ is $G$-clopen finite. 
    \item If $G$ Borel acts on $X$, the \textbf{Borel asymptotic separation index} of $X$ is $ \leq d$ (or ${{\textup{asi}}_{\mathbb{B}}}{\textup{(}}G \curvearrowright X{\textup{)}} \leq d$) if for any finite $A \subseteq G$ containing the identity, there is a Borel cover $\{ {V_0},{V_1}, \cdots ,{V_d}\}$ of $X$ such that for any $i \in d+1$, ${\mathfrak{F}_A}({V_i})$ is Borel finite.
    \item If $G$ acts on itself by left translation, the \textbf{asymptotic dimension} of $G$ is $\leq d$ (or $\textup{asdim}(G) \leq d$) if for any finite $A \subseteq G$ containing the identity, there is a cover $\{ V_0, V_1, \cdots, V_d \}$ of $G$ such that for any $i \in d + 1$, ${\mathfrak{F}_A}({V_i})$ is uniformly finite.
    
\end{itemize}
\end{Definition}

\begin{Remark}
Note that we will use the above definition for continuous action when the action is free. For example, let $G$ be a countably infinite discrete group, shift acting on $2^G$. Suppose $d = {\textup{asi}}{_c}(G \curvearrowright {2^{G}}) < \infty$. Then there is a clopen cover $\{ V_i \}_{i \in d+1}$ of $2^G$ such that for any $i$, $\mathfrak{F}_{\{1_G\}}({V_i})$ is $G$-clopen finite. Fix $g \ne 1_G$. Since $\{ x : g \cdot x = x \} = \bigcup_i \{ x \in V_i : g \cdot x = x \}$ is clopen, let $N_s$ be a basic open subset of this set, where $s : F \rightarrow 2$ and $F$ is a finite subset of $G$. Since $F$ is finite, take $h \in G$ such that $h \notin F \cup gF$. Extend $s$ to some $x \in 2^G$ such that $x(h) \ne x(g^{-1}h)$. Then $x \in N_s$ so $g \cdot x = x$, but $(g \cdot x )(h) \ne x(h)$, so we get a contradiction.
\end{Remark}

\begin{Lemma} \label{def contiasymdim}
Let $X$ be a second countable Hausdorff space with a countable discrete group $G$ continuously and freely acting on $X$. Fix the induced distance function on $X$. Then for any $d \in \omega $ the following are equivalent:
\begin{enumerate}
\item For any $n \geq 1$ there is a uniformly bounded $G$-clopen equivalence relation $E$ on $X$ such that for any $x \in X$, $B(x;n)$ meets at most $d+1$-many $E$-equivalence classes.
\item For any $n \geq 1$ there is a clopen covering $\{ {V_0},{V_1}, \cdots ,{V_d}\}$ of $X$ such that for any $i = 0,1, \cdots ,d$, ${\mathfrak{F}_n}({V_i})$ is $G$-clopen uniformly finite.
\item For any $n \geq 1$ there is a disjoint clopen covering $\{ {V_0},{V_1}, \cdots ,{V_d}\}$ of $X$ such that for any $i = 0,1, \cdots ,d$, ${\mathfrak{F}_n}({V_i})$ is $G$-clopen uniformly finite.
\item For any finite $A \subseteq G$ containing the identity there is a uniformly bounded $G$-clopen equivalence relation $E$ on $X$ such that for any $x \in X$, $B(x;A)$ meets at most $d+1$-many $E$-equivalence classes.
\item For any finite $A \subseteq G$ containing the identity there is a clopen covering $\{ {V_0},{V_1}, \cdots ,{V_d}\}$ of $X$ such that for any $i = 0,1, \cdots ,d$, ${\mathfrak{F}_A}({V_i})$ is $G$-clopen uniformly finite.
\item For any finite $A \subseteq G$ containing the identity there is a disjoint clopen covering $\{ {V_0},{V_1}, \cdots ,{V_d}\}$ of $X$ such that for any $i = 0,1, \cdots ,d$, ${\mathfrak{F}_A}({V_i})$ is $G$-clopen uniformly finite.
\end{enumerate}
The same holds for standard asymptotic dimension, standard asymptotic separation index, continuous asymptotic separation index, Borel asymptotic dimension, and Borel asymptotic separation index.
\end{Lemma}
\begin{proof}
The proof of the equivalence of (1), (2), and (3) is exactly the same as in \cite{CJMST}, Lemma 3.1 modulo the clopenness argument. The proof for the  equivalence of (4), (5), and (6) is very similar as well, but we provide a proof for the sake of completeness. Without loss of generality, $A$ in (4), (5) and (6) is considered symmetric.
\par
(6)$\Rightarrow$(4) Apply (6) with $A^2$ to get a disjoint clopen covering $\{ {V_0},{V_1}, \cdots ,{V_d}\}$ of $X$ such that for any $i = 0,1, \cdots ,d$, ${\mathfrak{F}_{A^2}}({V_i})$ is $G$-clopen uniformly finite. Take $E = \bigcup\nolimits_{i = 0}^d {{\mathfrak{F}_{A^2}}({V_i})}$. Then $E$ is a $G$-clopen uniformly bounded equivalence relation on $X$. Suppose there are $x_0, x_1, \cdots x_{d+1} \in B(x;A)$ which are mutually not $E$-related. Since $ {V_0},{V_1}, \cdots ,{V_d}$ are disjoint, by the pigeonhole principle there are $x_i, x_j \in V_k$ for some $k$, $i \ne j$. Since $x_i$ and $x_j$ are $A^2$-related, they are ${{\mathfrak{F}_{A^2}}({V_k})}$-related, which is a contradiction.
\par
(4)$\Rightarrow$(5) Apply (4) with $A^{d+2}$ to get a uniformly bounded $G$-clopen equivalence relation $E$ on $X$ such that for any $x \in X$, $B(x;A^{d+2})$ meets at most $d+1$-many $E$-equivalence classes. For each $i = 0,1, \cdots ,d$ define 
\[{V_i} = \{ x \in X:B(x;A^{i+1}){\text{ and }}B(x;A^{i+2}){\text{ both meet exactly }}i + 1{\text{ many }}E{\text{-classes}}\}. \]
Then ${V_0},{V_1}, \cdots ,{V_d}$ clopen cover $X$. Indeed, take any $x$ and consider $B(x;A^{i+1})$, $i = 0, \cdots ,d+1$. Since $B(x;A)$ (trivially) meets at least one $E$-class and $B(x;A^{d+2})$ meets at most $d+1$-many $E$-classes, by the pigeonhole principle there is an $i = 0, 1, \cdots ,d$ such that $B(x;A^{i+1})$ and $B(x;A^{i+2})$ both meet exactly $i+1$ many $E$-classes. Hence $x \in V_i$. Moreover,
\[{V_i} = ({C_{i,i + 1}}\backslash {C_{i,i + 2}}) \cap ({C_{i + 1,i + 1}}\backslash {C_{i + 1,i + 2}})\]
where 
\begin{align*}
x \in C_{i,j} &\iff B(x; A^{i+1}) \text{ meets at least } j\text{-many } E\text{-classes} \\
&\iff \exists g_0, \dots, g_{j-1} \in A^{i+1} \; \forall s < t < j \;\, (g_s \cdot x, g_t \cdot x) \notin E
\end{align*}
so that $C_{i,j}$ is clopen and so $V_i$ as well. Now it is enough to show that ${\mathfrak{F}_A}({V_i})$ is uniformly bounded.

We claim that for any $x \in V_i$,  ${[x]_{{\mathfrak{F}_A}\left( {{V_i}} \right)}} \subseteq B({[x]_E};{A^{i + 1}})$. Let $y \in V_i$ be such that $y{\mathfrak{F}_A}({V_i})x$. Hence there is $k \in \omega$ and $x_1, x_2, \cdots , x_k \in V_i$ such that for any $j \in k+1$ $x_j$ and $x_{j+1}$ are $A$-related, where $x_0 = x$ and $x_{k+1} = y$. Since $B(x_1;A^{i+2})$ meets $[x]_E$ and $x_1 \in V_i$, $B(x_1;A^{i+1})$ also meets $[x]_E$. Then $B(x_2;A^{i+2})$ meets $[x]_E$, so since $x_2 \in V_i$, $B(x_2;A^{i+1})$ also meets $[x]_E$. Continuing in this fashion, we get $B(x_{k+1};A^{i+1})$ meeting $[x]_E$ so the proof of the claim is complete. Since $E$ is uniformly bounded, we are done.
\par
(5)$\Rightarrow$(6) is trivial.
\par
(5)$\Rightarrow$(2) Since ${B_{G} }(1_G;n)$ is finite, let $\{ {V_0},{V_1}, \cdots ,{V_d}\}$ witness (5) with $A = {B_{G} }(1_G;n)$. 
\par
(2)$\Rightarrow$(5) Take $n \geq 1$ such that $A \subseteq {B_{G} }(1_G;n)$ and let $\{ {V_0},{V_1}, \cdots ,{V_d}\}$ witness (2) at this $n$.
\end{proof}

\begin{Remark} \label{hop bound}
The following argument will frequently be used and also is found in \cite{CJMST}. 
\begin{enumerate}
    \item Let $X$ be a set with a group $G$ acting on $X$. Let $U,V \subseteq X$ and $a,r,b \subseteq G$ be finite symmetric sets containing the identity. If $U \subseteq B(V;a)$ and ${\mathfrak{F}_{ara}}(V)$ is uniformly bounded by $b$, then ${\mathfrak{F}_r}(U)$ is uniformly bounded by $aba$. Indeed, let $x{\mathfrak{F}_{r}}(U)y$ and let $x = {u_0},{u_1}, \cdots ,{u_n} = y$ be a sequence of points in $U$ with ${u_i}$ and ${u_{i + 1}}$ being $r$-related for all $i$. Then since $U \subseteq B(V;a)$, there are points ${v_0},{v_1}, \cdots ,{v_n}$ in $V$ which are $a$-related to ${u_0},{u_1}, \cdots ,{u_n}$ respectively. Then ${v_i}$ and ${v_{i + 1}}$ are $ara$-related, so ${v_0}{\mathfrak{F}_{ara}}(V){v_n}$. Therefore, $x$ and $y$ are $aba$-related.
    \item  Likewise, let $(X,\rho)$ be an extended metric space with $U,V \subseteq X$ and $a,r,b \geq 0$. If $U \subseteq B_{\rho}(V;a)$ and ${\mathfrak{F}_{2a+r}}(V)$ is uniformly bounded by $b$, then ${\mathfrak{F}_r}(U)$ is uniformly bounded by $2a+b$.
\end{enumerate}

\end{Remark}

For the following lemmas and theorems, the proof is similar to \cite{CJMST}, Lemma 4.5.

\begin{Lemma}[Fractalization Lemma] \label{Fractalization Lemma II}
Let $G$ be a countable discrete group. Let $X$ be a zero dimensional second countable Hausdorff space with $G$ continuously acting on $X$. Let $\{ {V_n}\}_{n \in \omega}$ be a sequence of nonempty clopen sets in $X$ and $a_n$, $b_n$, $c_n$, $r_n$ be nonempty symmetric finite subsets of $G$ containing the identity for any $n \in \omega$. If for any $n \in \omega$,
\begin{enumerate}
    \item ${\mathfrak{F}_{{a_n}^6}}({V_n})$ is uniformly bounded by $b_n$,
    \item ${\mathfrak{F}_{{a_n}{r_n}{a_n}}}({V_n})$ is uniformly bounded by $c_n$,
    \item \textup{(}Fast growing condition of $\{ {a_n}\}_{n \in \omega}$\textup{)} 
    $${a_{n }} \supseteq r_n ({{\tilde b}_{n-1} \cup {\tilde b}_{n-1}^{-1}}) \supseteq {r_{n}} \supseteq ({{\tilde b}_{n-1} \cup {\tilde b}_{n-1}^{-1}}),$$
    where ${{\tilde b}_n}: = \prod\nolimits_{i = 0}^n {{a_{i}}^2{b_{i}}{a_{i}}^2}$ and ${{\tilde b}_{-1}} = \{ 1_G \}$,
\end{enumerate}
then there is a sequence of clopen sets $\{ {U_n}\}_{n \in \omega}$ in $X$, a \textbf{fractalization} of $\{ {V_n}\}_{n \in \omega}$, such that 
\begin{enumerate}
    \item For any $n \in \omega$, ${V_n} \subseteq {U_n} \subseteq B({V_n};\,r_n)$,
    \item For any $n \in \omega$, $\mathfrak{F}_{{r_n}}({U_n})$ is uniformly bounded by $a_n c_n a_n$,
    \item \textup{(}hit or miss property\textup{)} For any $n \in m \in \omega$ and $x \in U_n$, ${B}(x;{r_n}) \cap {U_m} = \emptyset$ or ${B}(x;{r_n}) \subseteq {U_m}$,
    \item \textup{(}crusted toast property\textup{)} For any $n \in m \in \omega$ and a ${\mathfrak{F}_{r_n}}({U_n})$-class $D$, $B(D;r_n) \cap {U_m} = \emptyset$ or $B(D;r_n)$ is ${\mathfrak{F}_{r_n}}({U_m})$-related.
\end{enumerate}

\end{Lemma}
\begin{proof}
Let $n \in \omega$. Note that by using the argument in Remark \ref{hop bound}, $\mathfrak{F}_{{a_n}^2}(B({V_n};{a_n}^2))$ is uniformly bounded by ${a_n}^2 {b_n} {a_n}^2$. Let $A \subseteq X$. Define 
\[{s_n}(A): = A \cup [A \cap {B({V_n};{a_n}^2)]_{\mathfrak{F}_{{a_n}^2}(B({V_n};{a_n}^2))}}.\]
Then ${s_n}(A)$ $\subseteq$ $B(A;{{a_n}^2 {b_n}{a_n}^2})$ and if $A$ is clopen in $X$, ${s_n}(A)$ is also clopen in $X$. (Since ${\mathfrak{F}_{{a_n}^2}(B({V_n};{a_n}^2))}$ is uniformly bounded, it is uniformly finite by some $N$. Therefore,
\[
\begin{aligned}
x \in s_n(A) \iff x \in A \;\;\text{or}\,\, x \in B(V_n; a_n^2) \text{ and } \exists l < N \\
   \exists h_0, h_1, \dots, h_l \in a_n^2 \;\; \forall j \le l, 
  (h_j^{-1}h_{j-1}^{-1} \cdots h_0^{-1}) &\cdot x \in B(V_n; a_n^2) \\
  \& (h_l^{-1}h_{l-1}^{-1} \cdots h_0^{-1}) &\cdot x \in A
\end{aligned}
\]
.) Let ${U_0}: = {V_0}$ and by induction, let ${U_n}: = {s_0} \circ {s_1} \circ  \cdots  \circ {s_{n - 1}}({V_n})$. Note that for any $n$, $U_n$ is clopen in $X$ and ${V_n} \subseteq {U_n} \subseteq B({V_n};{{\tilde b}_{n - 1}^{-1}})$. The latter inclusion is because, using the fact that $\mathfrak{F}_{{a_n}^2}(B({V_n};{a_n}^2))$ is uniformly bounded by ${a_n}^2 {b_n} {a_n}^2$ and using the fast growing condition of $\{ {a_n}\}_{n \in \omega}$, 
\begin{equation}
    \begin{split}
        {U_n} &= {s_0} \circ {s_1} \circ  \cdots  \circ {s_{n - 1}}({V_n}) \\ 
              &\subseteq {s_0} \circ {s_1} \circ  \cdots  \circ {s_{n - 2}}(B({V_n};{a_{n-1}}^2 {b_{n-1}} {a_{n-1}}^2)) \\
              &\subseteq {s_0} \circ {s_1} \circ  \cdots  \circ {s_{n - 3}}({B}({B}({V_n};{a_{n-1}}^2 {b_{n-1}} {a_{n-1}}^2);{a_{n-2}}^2 {b_{n-2}} {a_{n-2}}^2)) \\
              &\subseteq  \cdots \\
              &\subseteq {B}( \cdots ({B}({B}({V_n};{a_{n-1}}^2 {b_{n-1}} {a_{n-1}}^2);{a_{n-2}}^2 {b_{n-2}} {a_{n-2}}^2); \cdots ;{a_{0}}^2 {b_{0}} {a_{0}}^2) \\
              &\subseteq {B}({V_n};{{\tilde b}_{n - 1}^{-1}}).
    \end{split}
\end{equation}
Hence using the argument in Remark \ref{hop bound} again,  $\mathfrak{F}_{{r_n}}({U_n})$ is uniformly bounded by ${a_n} {c_n} {a_n}$. 
\par
Let $n < m$ and $x \in U_n$. We claim that either ${B}(x;{a_n}) \subseteq {s_n} \circ {s_{n + 1}} \circ  \cdots  \circ {s_{m - 1}}({V_m})$ or ${B}(x;{a_n}) \cap {s_n} \circ {s_{n + 1}} \circ  \cdots  \circ {s_{m - 1}}({V_m}) = \emptyset$. Indeed, since ${U_n} \subseteq {B}({V_n};{a_n})$ we get ${B}(x;{a_n}) \subseteq {B}({V_n};{a_n}^2)$ so that ${B}(x;{a_n})$ is $\mathfrak{F}_{{a_n}^2}({B}({V_n};{a_n}^2))$-related (i.e. $B(x;{a_n})$ is contained in a single $\mathfrak{F}_{{a_n}^2}({B}({V_n};{a_n}^2))$-class). Assume ${B}(x;{a_n}) \cap {s_n} \circ {s_{n + 1}} \circ  \cdots  \circ {s_{m - 1}}({V_m}) \ne \emptyset$. Then 
\begin{equation}
\begin{split}
{B}(x;{a_n}) &\subseteq {[{s_{n+1}} \circ  \cdots  \circ {s_{m - 1}}({V_m}) \cap {B}({V_n};{a_n}^2)]_{\mathfrak{F}_{{a_n}^2}({B}({V_n};{a_n}^2))\,}} \\
                         &\subseteq {s_n} \circ {s_{n + 1}} \circ  \cdots  \circ {s_{m - 1}}({V_m})
\end{split}
\end{equation}
where the first inclusion holds because, taking $A = {s_{n+1}} \circ {s_{n + 2}} \circ  \cdots  \circ {s_{m - 1}}({V_m})$, 
$${s_n} \circ {s_{n + 1}} \circ  \cdots  \circ {s_{m - 1}}({V_m}) =A \cup [A \cap {B({V_n};{a_n}^2)]_{\mathfrak{F}_{{a_n}^2}(B({V_n};{a_n}^2))}}$$
so that if ${B}(x;{a_n})$ meets $A$, it is also $\mathfrak{F}_{{a_n}^2}({B}({V_n};{a_n}^2))$-related so it is in $[A \cap {B({V_n};{a_n}^2)]_{\mathfrak{F}_{{a_n}^2}(B({V_n};{a_n}^2))}}$. 

By the claim, if ${B}(x;{a_n}) \subseteq {s_n} \circ {s_{n + 1}} \circ  \cdots  \circ {s_{m - 1}}({V_m})$ holds then ${B}(x;{r_n}) \subseteq U_m$ and if ${B}(x;{a_n}) \cap {s_n} \circ {s_{n + 1}} \circ  \cdots  \circ {s_{m - 1}}({V_m}) = \emptyset$ holds then by the fast growing condition of $\{ {a_n}\}$, ${B}(x;{r_n}) \cap {U_m} = \emptyset $.
\par
Finally, to prove the crusted toast property, let $n < m$ and let $D$ be a ${\mathfrak{F}_{r_n}}({U_n})$-class. If there is some $x \in B(D;{r_n}) \cap {U_m}$ and $y \in B(D;{r_n})$, there are $k \in \omega$ and ${x_1},{x_2}, \cdots ,{x_{k - 1}} \in U_n$ such that for any $i \in k$, $x_i$ and $x_{i+1}$ are $r_n$-related, where $x_0 = x$ and $x_k = y$. Since ${x_0} = x \in B({x_1};{r_n}) \cap {U_m}$ and $x_1 \in U_n$, by the hit or miss property $B({x_1};{r_n}) \subseteq {U_m}$. Hence $x_1 \in B({x_2};{r_n}) \cap {U_m}$ and $x_2 \in U_n$ so by using the hit or miss property again we get $B({x_2};{r_n}) \subseteq {U_m}$. Continuing this process we get $x_3 , \cdots , x_{k-1}, y = x_k \in U_m$ and we are done.
\end{proof}

\begin{Remark} \label{rmk Fractalization Lemma II}
The Fractalization Lemma \ref{Fractalization Lemma II} will frequently be used with the following arguments. Let $G$ be a countable discrete group. Let $X$ be a zero dimensional second countable Hausdorff space with $G$ continuously and freely acting on $X$. Assume $d = {\text{asdi}}{{\text{m}}_c}(G \curvearrowright X) < \infty$. 

\begin{enumerate}
    \item Construct a \textbf{sufficiently fast growing sequence of finite symmetric subsets of $G$}, $1_G \in {a_0} \subset \subset  {a_1} \subset \subset {a_2} \subset \subset  \cdots $ as follows. 
    \par
    Fix any sequence of nonempty finite symmetric subsets of $G$ containing the identity, ${({r_n})_{n \in \omega }}$. Pick any nonempty finite symmetric $a_0$ containing $r_0$. In the induction step, assume ${a_n},{a_{n-1}},\cdots ,{a_1},{a_0}$ are defined. Since $d := {\text{asdi}}{{\text{m}}_c}{\text{(}}G \curvearrowright X{\text{)}} < \infty$, let ${\mathcal{V}^n} = \{ V_0^n,V_1^n, \cdots ,V_d^n\} $ be a clopen cover of $X$ such that for any $i = 0,1, \cdots ,d$, ${\mathfrak{F}_{(a_n)^6}}(V_i^n)$ is uniformly bounded, say, by finite symmetric ${b_n}$ containing the identity. Pick ${a_{n + 1}} \supset {r_{n + 1}}(\tilde b_{n} \cup \tilde b_{n}^{-1}) \supset {r_{n + 1}} \supset (\tilde b_{n} \cup \tilde b_{n}^{-1})$ where $\tilde b_{n} = \prod\nolimits_{i = 0}^n {{a_{i}}^2{b_{i}}{a_{i}}^2} $.
    \par
    Fix $i \in d+1$. Use Fractalization Lemma \ref{Fractalization Lemma II} to produce $\{ {U_i^n}\}_{n \in \omega}$, a fractalization of $\{ {V_i^n}\}_{n \in \omega}$. 
    \item Let ${({r_n})_{n \in \omega }}$ be $\subseteq$-increasing. Fix $n \in \omega$ and $x \in X$. Let $r \subseteq G$ be a finite symmetric containing the identity of $G$ such that $r^2 \subseteq r_n$. We claim that for any $i \in d+1$, there is at most one $n' > n$ where $U^{n'}_i$ divides $B(x;r)$. To see this, assume $n'' > n' > n$ and $U^{n'}_i$, $U^{n''}_i$ both divide $B(x;r)$. Let $x' \in U^{n'}_i \cap B(x;r)$. Then $B(x;r) \subseteq B(x';r^2) \subseteq B(x';r_n) \subseteq B(x';r_{n'})$. Since $U^{n''}_i \cap B(x;r) \ne \emptyset$, by the hit or miss property, $B(x;r) \subseteq B(x';r_{n'}) \subseteq U^{n''}_i$ which contradicts that $U^{n''}_i$ divides $B(x;r)$.
\end{enumerate}

\end{Remark}

The following theorem and its proof are similar to \cite{CJMST}, Theorem 7.3, modulo the clopen argument. 

\begin{Theorem} \label{incr conti asym implies conti liminf}
Let $X$ be a zero dimensional second countable Hausdorff space with a countable discrete group $G$ continuously and freely acting on $X$. Assume 
\begin{itemize}
    \item There is a sequence of countable subgroups $\{ {G_n}\}_n$ of $G$ such that \par \noindent $\lim {\inf _n}{G_n} = G$,
    \item For any $n$, ${d_n}: = {\text{asdi}}{{\text{m}}_c}({G_n} \curvearrowright X) < \infty $.
\end{itemize}
Then $E_G^X$ is the liminf of $G$-clopen uniformly bounded equivalence relations on $X$.
\end{Theorem}
\begin{proof}
If $G$ is finite, $E^X_G$ is uniformly bounded by $G$ so assume $G$ is countably infinite. Without loss of generality, $\{ {G_n}\}_n$ is a (non-strictly) increasing sequence of subgroups of $G$ (Consider $\bigcap_{i \geq n} G_i$ which is a subgroup of $G$). Then $\{ {d_n}\}_{n \in \omega}$ is a sequence of (non-strictly) increasing natural numbers. Construct a sufficiently fast growing sequence of finite symmetric subsets of $G$, $1_G \in {r_0} \subset \subset  {r_1} \subset \subset {r_2} \subset \subset  \cdots $, such that $G \upharpoonright n + 1 \subseteq {r_n}$. Without loss of generality, ${r_n} \subseteq {G_n}$ (by sufficiently fast thinning out $\{ G_n \}_n$). We will construct a sequence of finite clopen covers of $X$, $\{ {\mathcal{U}^n},{\mathcal{U}^{n,j}}:n \in \omega ,j \in {d_{n + 1}} + 1\}$, such that 
\begin{enumerate} \label{incr conti asym implies conti liminf _1}
    \item for any $n \in \omega$ and $j \in {d_{n + 1}} + 2$, define ${\mathcal{U}^{n,j}} := \{ U_0^{n,j},U_1^{n,j}, \cdots U_{{d_n}}^{n,j}\}$ and ${\mathcal{U}^n} := {\mathcal{U}^{n,d_{n+1} +1}}$,
    \item for any $n \in \omega$, $i \in d_n + 1$ and $j \in d_{n+1} + 2$, ${\mathfrak{F}_{{{({r_n})}^2}}}(U_i^{n,j})$ is uniformly bounded by $r_{n+1}$,
    \item \label{incr conti asym implies conti liminf _1_3} For any $k \leq n \in \omega$ and $x \in X$, there are at most $d_k + 1$-many $\mathcal{U}$ in $\{ {\mathcal{U}^l},{\mathcal{U}^{n,j}}:l = k,k + 1, \cdots ,n\,\,\& \,\,j \in {d_{n + 1}} + 1\}$ such that $\mathcal{U}$ divides $B(x;r_k)$,
\end{enumerate}
as in Figure \ref{fig:clopen-covers}.

% COMPLETE FIGURE -- independently adjustable rectangle dimensions.
% Required in the manuscript preamble:
%   \usepackage{tikz}
\usetikzlibrary{arrows.meta}
% This file already includes \begin{figure} and \end{figure}.

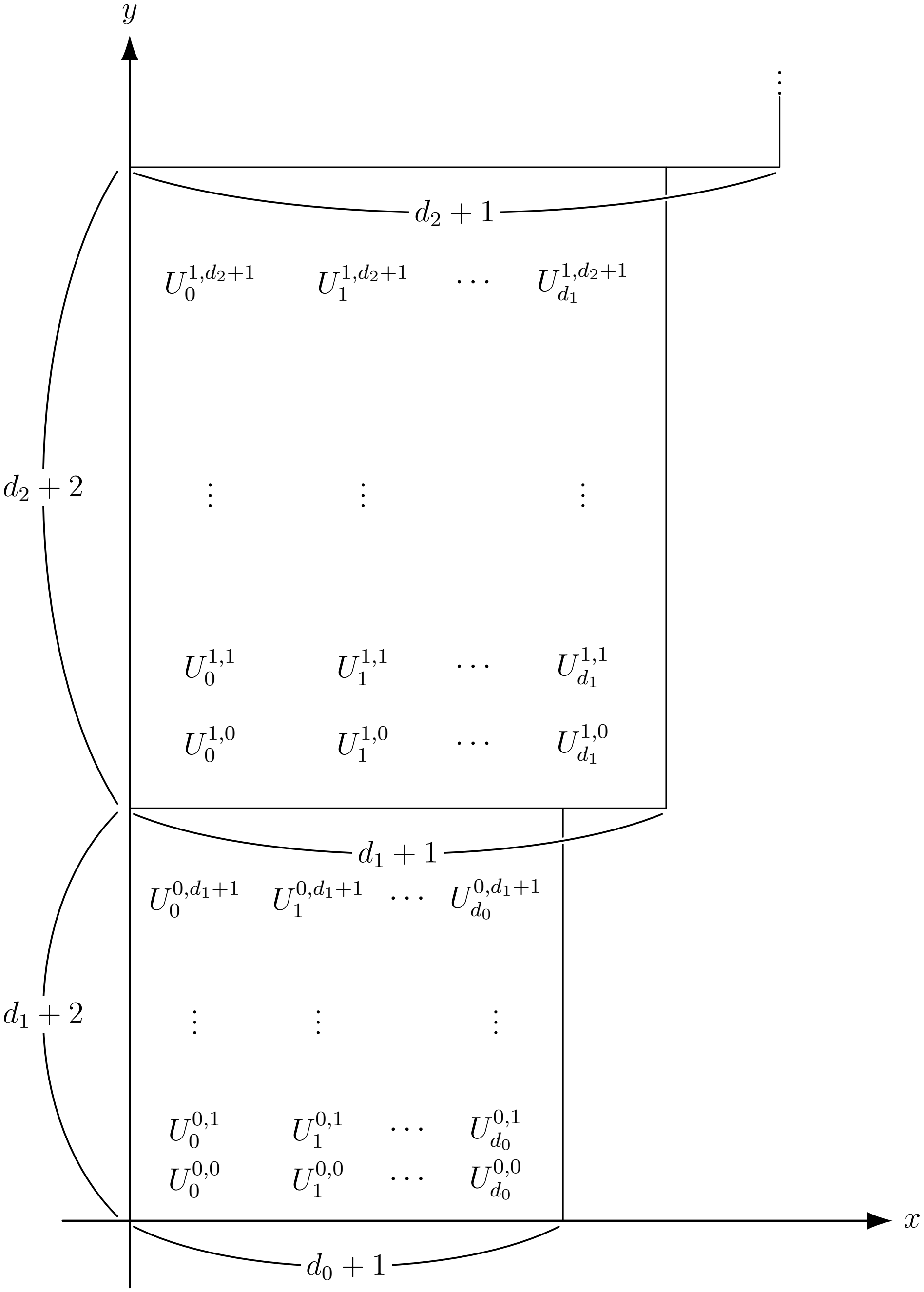
\begin{figure}[htbp]
\centering
\begingroup

% ==============================================================
% EDIT THESE FIVE NUMBERS TO CHANGE THE ACTUAL WIDTHS AND HEIGHTS.
% Units are centimetres when \FigureScale is 1.
% ==============================================================
\def\Wzero{4.20}    % Horizontal d_0+1: width of the lower rectangle.
\def\Wone{5.20}     % Horizontal d_1+1: width of the upper rectangle.
\def\Wtwo{6.30}     % Horizontal d_2+1: width at the next level.
\def\Hlower{5.60}   % Vertical d_1+2: height of the lower rectangle.
\def\Hupper{8.70}   % Vertical d_2+2: height of the upper rectangle ONLY.

% Optional: uniformly scale the WHOLE diagram, preserving proportions.
\def\FigureScale{1.00}

% Derived levels. Do not enter the upper rectangle's height twice:
% its top is at Hlower + Hupper, not at Hupper.
\pgfmathsetmacro{\Hone}{\Hlower}
\pgfmathsetmacro{\Htwo}{\Hlower+\Hupper}

\begin{tikzpicture}[
    x=1cm, y=1cm,
    scale=\FigureScale, transform shape,
    line cap=round, line join=round,
    every node/.style={font=\small},
    boundary/.style={line width=.55pt},
    dimension/.style={font=\normalsize,fill=white,inner sep=2pt},
    length curve/.style={
      draw=black, line width=.70pt,
      preaction={draw=white,line width=2.4pt}
    }
  ]

  % Axes extend automatically beyond the resized blocks.
  \draw[-{Latex[length=3.5mm,width=2.4mm]},line width=.85pt]
    (-.65,0) -- ({\Wtwo+1.1},0) node[right] {$x$};
  \draw[-{Latex[length=3.5mm,width=2.4mm]},line width=.85pt]
    (0,-.90) -- (0,{\Htwo+1.80}) node[above] {$y$};

  % Block boundaries.
  \draw[boundary] (\Wzero,0) -- (\Wzero,\Hone);
  \draw[boundary] (\Wone,\Hone) -- (\Wone,\Htwo);
  \draw[boundary] (0,\Hone) -- (\Wone,\Hone);
  \draw[boundary] (0,\Htwo) -- (\Wtwo,\Htwo);
  \draw[boundary] (\Wtwo,\Htwo) -- (\Wtwo,{\Htwo+.95});
  \node at (\Wtwo,{\Htwo+1.25}) {$\vdots$};

  % Lower block: every position depends on Wzero and Hlower.
  \foreach \column/\index in {.15/0,.435/1,.845/{d_0}} {
    \node at ({\column*\Wzero},{.10*\Hlower})
      {$U_{\index}^{0,0}$};
    \node at ({\column*\Wzero},{.22*\Hlower})
      {$U_{\index}^{0,1}$};
    \node at ({\column*\Wzero},{.50*\Hlower})
      {$\vdots$};
    \node at ({\column*\Wzero},{.78*\Hlower})
      {$U_{\index}^{0,d_1+1}$};
  }
  \foreach \row in {.10,.22,.78} {
    \node at ({.64*\Wzero},{\row*\Hlower}) {$\cdots$};
  }

  % Upper block: the baseline is Hone; its own height is Hupper.
  \foreach \column/\index in {.15/0,.435/1,.845/{d_1}} {
    \node at ({\column*\Wone},{\Hone+.10*\Hupper})
      {$U_{\index}^{1,0}$};
    \node at ({\column*\Wone},{\Hone+.22*\Hupper})
      {$U_{\index}^{1,1}$};
    \node at ({\column*\Wone},{\Hone+.50*\Hupper})
      {$\vdots$};
    \node at ({\column*\Wone},{\Hone+.82*\Hupper})
      {$U_{\index}^{1,d_2+1}$};
  }
  \foreach \row in {.10,.22,.82} {
    \node at ({.64*\Wone},{\Hone+\row*\Hupper}) {$\cdots$};
  }

  % THREE horizontal dimension curves, bowed downward.
  \draw[length curve]
    (.04,-.08)
    .. controls ({.25*\Wzero},-.80) and ({.75*\Wzero},-.80)
    .. ({\Wzero-.04},-.08);
  \draw[length curve]
    (.04,{\Hone-.08})
    .. controls ({.25*\Wone},{\Hone-.80})
            and ({.75*\Wone},{\Hone-.80})
    .. ({\Wone-.04},{\Hone-.08});
  \draw[length curve]
    (.04,{\Htwo-.08})
    .. controls ({.25*\Wtwo},{\Htwo-.80})
            and ({.75*\Wtwo},{\Htwo-.80})
    .. ({\Wtwo-.04},{\Htwo-.08});

  % TWO vertical dimension curves, bowed left.
  \draw[length curve]
    (-.12,.06)
    .. controls (-1.08,{.25*\Hlower}) and (-1.08,{.75*\Hlower})
    .. (-.12,{\Hone-.06});
  \draw[length curve]
    (-.12,{\Hone+.06})
    .. controls (-1.08,{\Hone+.25*\Hupper})
            and (-1.08,{\Hone+.75*\Hupper})
    .. (-.12,{\Htwo-.06});

  % All FIVE dimension labels are drawn LAST, so none are overpainted.
  \node[dimension] at ({.5*\Wzero},-.62) {$d_0+1$};
  \node[dimension] at ({.5*\Wone},{\Hone-.62}) {$d_1+1$};
  \node[dimension] at ({.5*\Wtwo},{\Htwo-.62}) {$d_2+1$};
  \node[dimension] at (-.84,{.5*\Hlower}) {$d_1+2$};
  \node[dimension] at (-.84,{\Hone+.5*\Hupper}) {$d_2+2$};

\end{tikzpicture}
\endgroup

\caption{Schematic arrangement of the clopen covers
$\mathcal U^{n,j}=\{U_i^{n,j}:0\le i\le d_n\}$,
with $0\le j\le d_{n+1}+1$.}
\label{fig:clopen-covers}
\end{figure}

For the base case, produce fractalizations $\{ U_i^{0,j}:i \in {d_0} + 1,j \in d_1 + 2 \}$ as in Remark \ref{rmk Fractalization Lemma II} using $d_0 < \infty$ so that all ${\mathfrak{F}_{{{({r_0})}^2}}}(U_i^{0,j})$ are uniformly bounded by $r_1$ (by making $r_1$ grow reasonably fast). For $j \in d_1 + 2$, define $\mathcal{U}^{0,j}: = \{ U_i^{0,j}:i \in {d_0} + 1\}$ and ${\mathcal{U}^0}: = \mathcal{U}^{0,d_1 + 1}$. In the stage $n-1$, assume by inductive hypothesis that the fractalizations ${\mathcal{U}^{n - 1,0}},{\mathcal{U}^{n - 1,1}}, \cdots ,{\mathcal{U}^{n - 1,{d_n}}},{\mathcal{U}^{n - 1}}={\mathcal{U}^{n - 1,{d_n + 1}}}$ are defined so that for any $j \in d_n + 2$ and $i \in d_{n-1} + 1$, ${\mathfrak{F}_{(r_{n-1})^2}}(U_i^{n-1,j})$ is uniformly bounded by $r_n$ (by making $r_n$ grow reasonably fast). Since $d_n < \infty$, produce the fractalization $\{ \bar U_i^{n,j}:i \in {d_n} + 1,j \in d_{n+1}+2 \}$ as in Remark \ref{rmk Fractalization Lemma II} so that all ${\mathfrak{F}_{{({r_n})}^4}}(\bar U_i^{n,j})$ are uniformly bounded. Fix $j \in d_{n+1} + 2$. Let $\bar{\mathcal{U}}^{n,j} := \{ \bar{U}_0^{n,j}, \bar{U}_1^{n,j}, \dots, \bar{U}_{d_n}^{n,j} \}$. For $i \in d_n + 1$, let 
\[
U_i^{n,j}: = \bigcup {\{ C:C{\text{ is an}}\,\,{\mathfrak{F}_{{{({r_{n - 1}})}^2}}}(U_{i'}^{n - 1,i}){\text{-class}}\,\,\& \,\,i' \in {d_{n - 1}} + 1\,\,\& \,\,C \cap \bar U_i^{n,j} \ne \emptyset \} } 
\]
and ${\mathcal{U}^{n,j}}: = \{ U_0^{n,j},U_1^{n,j}, \cdots ,U_{{d_n}}^{n,j}\}$. Then 
$ \bar U_i^{n,j} \subseteq  U_i^{n,j}$ (since $\mathcal{U}^{n-1,i}$ covers $X$) and $U_i^{n,j}$ is clopen in $X$. (Since $\mathfrak F_{r_{n-1}^2}(U_{i'}^{n-1,i})$ is uniformly bounded (hence $G$-clopen) for every $i'<d_{n-1}+1$.) Hence, ${\mathcal{U}^{n,j}}$ clopen covers $X$. Also, by using Remark \ref{hop bound}, ${\mathfrak{F}_{{({r_n})}^2}}(U_i^{n,j})$ is uniformly bounded. Add a reasonably fast growing condition to $r_{n+1}$ so that ${\mathfrak{F}_{{{({r_{n}})}^2}}}(U_i^{n,j})$ is uniformly bounded by $r_{n+1}$. Now it remains to show (\ref{incr conti asym implies conti liminf _1_3}). Let ${\mathcal{U}^n}: = {\mathcal{U}^{n,{d_{n + 1}} + 1}}$. Let $k \leq n$ and $x \in X$. First consider the case $k=n$. Then by the pigeonhole principle, there are at most $d_n + 1$-many $j \in d_{n+1} + 2$ such that ${\bar {\mathcal{U}}}^{n,j}$ divides $B(x;(r_n)^2)$. Hence, there are at most $d_n + 1$-many $j \in d_{n+1} + 2$ such that ${ {\mathcal{U}}}^{n,j}$ divides $B(x;r_n)$, using the fact that if $U_i^{n,j}$ divides $B(x;r_n)$, $\bar{U}_i^{n,j}$ divides $B(x;(r_n)^2)$ (Let $y \in B(x;r_n) \cap U_i^{n,j}$ and $y' \in B(x;r_n) \setminus U_i^{n,j}$. Then there is an $i' \in d_{n-1} + 1$ and a  ${\mathfrak{F}_{{{({r_{n - 1}})}^2}}}(U_{i'}^{n - 1,i}){\text{-class}}$ $C$ containing $y$ such that some $y'' \in C \cap \bar{U}_i^{n,j}$. Hence, $x$ is $(r_n)^2$-related to $y'' \in \bar{U}_i^{n,j}$ so that $y'' \in B(x;(r_n)^2) \cap \bar{U}_i^{n,j}$. Since $y' \in B(x;(r_n)^2) \setminus \bar U_i^{n,j}$, $\bar U_i^{n,j}$ divides $B(x;(r_n)^2)$). Next, consider the case $k < n$. We show 
\begin{multline*}
    \# (j \in {d_{n + 1}} + 2:{\mathcal{U}^{n,j}}{\text{ divides}}\,\,B(x;{r_k})) \leq \\
    \# (j \in {d_n} + 1:{\mathcal{U}^{n - 1,j}}{\text{ divides}}\,\,B(x;{r_k})).
\end{multline*}
If this is proved, we are done with the induction hypothesis that there are at most $d_k + 1$-many $\mathcal{U}$ in $\{ {\mathcal{U}^l},{\mathcal{U}^{n-1,j}}:l = k,k + 1, \cdots ,n-1\,\,\& \,\,j \in {d_n} + 1\}$ such that $\mathcal{U}$ divides $B(x;r_k)$. For this, we show there is an injection from $J_1 := \{ j \in {d_{n + 1}} + 2:{\mathcal{U}^{n,j}}{\text{ divides}}\,\,B(x;{r_k}) \}$ to $J_2 := \{ j \in {d_n} + 1:{\mathcal{U}^{n - 1,j}}{\text{ divides}}\,\,B(x;{r_k}) \}$. 
First, define a function $\varphi(j)=\min\{i\in d_n+1:U_i^{n,j}\text{ divides }B(x;r_k)\}$ from $J_1$ to $J_2$. To see this function is well defined, assume there is $j \in d_{n+1} + 2$ so that $\mathcal{U}^{n ,j}$ divides $B(x;{r_k})$. Then taking $i = \varphi(j)$, $U_i^{n,j}$ divides $B(x;r_k)$. Suppose for any $i' \in d_{n-1} + 1$, $U_{i'}^{n - 1,i}$ does not divide $B(x;r_k)$, so that $B(x;r_k)$ hits or misses $U_{i'}^{n - 1,i}$. Let $y \in U_i^{n,j} \cap B(x;r_k)$. Then there are \(i'\in d_{n-1}+1\) and an \(\mathfrak F_{r_{n-1}^2}(U_{i'}^{n-1,i})\)-class \(C\) such that $y\in C$ and $C\cap\bar U_i^{n,j}\ne\varnothing$. Therefore, $B(x;r_k)$ hits $U_{i'}^{n - 1,i}$ so that $B(x;r_k) \subseteq U_{i'}^{n - 1,i}$. Also, since $B(x;r_k)$ is ${\mathfrak{F}_{{{({r_{n - 1}})}^2}}}(U_{i'}^{n - 1,i})$-related, $B(x;r_k) \subseteq C \subseteq U_i^{n,j}$, which is a contradiction.
Second, to show that $\varphi$ is injective, let $j_1 \ne j_2 \in d_{n+1} +2$ such that ${\mathcal{U}^{n,j_1}}$ and ${\mathcal{U}^{n,j_2}}$ divide $B(x;r_k)$. Then there exist $i_1,i_2 \in d_n + 1$ such that $U_{i_1}^{n,j_1}$ and $U_{i_2}^{n,j_2}$ divide $B(x;r_k)$. Then by Remark~\ref{rmk Fractalization Lemma II}, $i_1 \ne i_2$. Also, ${\mathcal{U}^{n-1,i_1}}$ and ${\mathcal{U}^{n-1,i_2}}$ divide $B(x;r_k)$.

For $n \in \omega$, define the equivalence relation $\mathfrak{F}_{n}^*$ on $X$ as 
\[x\mathfrak{F}_{n}^*y\,\,: \Leftrightarrow \,\,\forall U \in {\mathcal{U}^n}\,\,x,y \notin U\,\,{\text{or}}\,\,x{\mathfrak{F}_{{{({r_n})}^2}}}(U)y.\]
Then $\mathfrak{F}_{n}^*$ is uniformly bounded and $G$-clopen. To show $\lim {\inf _n}\mathfrak{F}_{n}^* = E_G^X$, assume $xE_G^Xy$ so that $x$ and $y$ are $r_k$-related for some $k \in \omega$. Then for any $n \geq k$, there are at most $d_k + 1$-many $\mathcal{U}$ in $\{ {\mathcal{U}^l},{\mathcal{U}^{n,j}}:l = k,k + 1, \cdots ,n\,\,\& \,\,j \in {d_{n + 1}} + 1\}$ such that $\mathcal{U}$ divides $B(x;r_k)$. Hence, there are at most $d_k + 1$-many $n \geq k$ such that $\mathcal{U}^n$ divides $B(x;r_k)$. This means that for large $n \geq k$, $B(x;r_k)$ hits or misses $\mathcal{U}^n$, so that $x\mathfrak{F}_{n}^*y$.

\end{proof}

The following was proven in \cite{CJMST}, Theorem 6.4 and Theorem 10.7.

\begin{Theorem} \label{polycyclic asdmin coincides}
Let $G$ be a polycyclic (so countable) discrete group.
\begin{enumerate}
    \item If $G$ is continuously and freely acting on a zero dimensional second countable Hausdorff space $X$, then 
    $${\textup{asdim}_c}{\textup{(}}G \curvearrowright X{\textup{)}} = {\textup{asdim}}{\textup{(}}G \curvearrowright X{\textup{)}} = {\textup{asdim}}{\textup{(}}G{\textup{)}} < \infty.$$
    \item If $G$ acts freely in a Borel way on a standard Borel space $X$, then $${\textup{asdim}_{\mathbb{B}}}{\textup{(}}G \curvearrowright X{\textup{)}} = {\textup{asdim}}{\textup{(}}G \curvearrowright X{\textup{)}} = {\textup{asdim}}{\textup{(}}G{\textup{)}} < \infty.$$
\end{enumerate}

\end{Theorem}

Hence for ${\mathbb{Z}^n}$ continuously and freely acting on a zero dimensional Polish space $X$, ${{\textup{asdim}}_c}{\textup{(}}\mathbb{Z}^n \curvearrowright X{\textup{)}} = {{\textup{asdim}}_{\mathbb{B}}}{\textup{(}}\mathbb{Z}^n \curvearrowright X{\textup{)}} = {\textup{asdim}}{\textup{(}}\mathbb{Z}^n{\textup{)}} = n < \infty$.

In \cite{CJMST}, Corollary 5.5, it is proven that for a countable group $G$ which has uniform local polynomial volume-growth of degree $d \in \omega$, if $G$ Borel acts on a standard Borel space $X$,  ${\textup{asdim}}{_{\mathbb{B}}}(G \curvearrowright X) < 2 \cdot 5^d$. By Gromov, this holds when $G$ is a finitely generated virtually nilpotent group. 

\begin{Corollary}
Let $G$ be a countable locally polycyclic discrete group continuously and freely acting on a zero dimensional second countable Hausdorff space $X$. Then the orbit equivalence relation induced by $G$ on $X$ continuously embeds into $E_0$.
\end{Corollary}

\begin{proof}
    By \ref{polycyclic asdmin coincides}, \ref{incr conti asym implies conti liminf} and \ref{conti liminf unif bdd implies conti embed E_0}.
\end{proof}

\begin{Question}
Let $X$ be a zero dimensional second countable Hausdorff space with a countable discrete group $G$ continuously acting on $X$. If ${\textup{asdi}}{{\textup{m}}_c}{\textup{(}}G \curvearrowright F(X){\textup{)}} < \infty$, then does the orbit equivalence relation induced by $G$ on $X$ continuously embed into $E_0$?
\end{Question}

We will show in Theorem \ref{Zd-locally-finite-continuous-embedding} that this is true for $G = \mathbb{Z}^d \times L$, where $L$ is countable locally finite.

It is proved in \cite{GJKS} that the continuous chromatic number of the canonical Schreier graph induced by $\mathbb{Z}^d$ shift acting on $F(2^{\mathbb{Z}^d})$ is $3$ when $d=1$ and $4$ when $d \geq 2$. So the natural question arises whether we can color the space ``piecewise" with chromatic number $3$ when $d \geq 2$.

\begin{Definition}
Let $X$ be a space with a group $G$ continuously acting on it (with a suitable induced graph). Then we say the \textbf{piecewise continuous chromatic number} of $G \curvearrowright X$ is $\leq n$ if there is a finite $G$-invariant $G_\delta$ cover of $X$ such that each element (as a subspace with induced subgraph) has continuous chromatic number $\leq n$.
\end{Definition}

\begin{Theorem} \label{piecewise-conti-chromatic-number}
If $G=\mathbb{Z}^d$ is continuously and freely acting on a zero dimensional second countable Hausdorff space $X$ with the induced canonical Schreier graph, then there is a finite $G$-invariant $G_\delta$ cover of $X$ such that each element (as a subspace with induced subgraph) has a continuous crusted toast structure and has continuous chromatic number $\leq n$.

In particular, its piecewise continuous chromatic number is $\leq 3$.
\end{Theorem}
\begin{proof}

Note that $d = {\text{asdi}}{{\text{m}}_c}{\text{(}}G \curvearrowright X{\text{)}} < \infty$. We use induction to produce the sequence of suitable covers of $X$ and reasonably fast growing finite symmetric subsets of $G$, 
$1_G \in {r_{0}} \subset  \subset  \cdots  \subset  \subset {b_{n-1}} \subset  \subset {r_{n}} \subset  \subset {s_{n}} \subset  \subset {a_{n}} \subset  \subset {b_{n}} \subset  \subset {r_{n+1}} \subset  \subset  \cdots$, where $n \in \omega$.
In the $n \in \omega$ case, let ${r_{n}} \subseteq G$ be finite such that $b_{n-1} \subset  \subset {r_{n}}$. Use ${d}{\text{ = asdi}}{{\text{m}}_c}({G} \curvearrowright X) < \infty$ to produce a clopen cover $\{ \tilde V_0^{n},\tilde V_1^{n}, \cdots ,\tilde V_{{d}}^{n}\}$ of $X$ such that for any $i \in d + 1$, ${\mathfrak{F}_{(r_{n})^3}}\left( {\tilde V_i^{n}} \right)$ is $G$-clopen uniformly bounded by  ${s_{n}} \supset  \supset {r_{n}}$. Let ${a_{n}} \supset  \supset {s_{n}}$. Use ${d}{\text{ = asdi}}{{\text{m}}_c}({G} \curvearrowright X) < \infty$ again to produce a clopen cover $\{ \bar V_0^{n},\bar V_1^{n}, \cdots ,\bar V_{{d}}^{n}\}$ of $X$ such that for any $i \in d + 1$, ${\mathfrak{F}_{{(a_{n}})^6}}\left( {\bar V_i^{n}} \right)$ is $G$-clopen uniformly bounded by ${b_{n}} \supset  \supset {a_{n}}$. Let $V_{(i,j)}^{n}: = \tilde V_i^{n} \cap \bar V_j^{n}$ and ${\{ V_i^{n}\} _{i \in {{({d} + 1)}^2}}}: = {\{ V_{(i,j)}^{n}\} _{i,j \in ({d} + 1)}}$. 

In conclusion, we constructed a sequence of clopen sets $\{ V_i^{n}\} _{n \in \omega, i \in {{({d} + 1)}^2}}$ such that for any $n \in \omega$ and ${i \in {{({d} + 1)}^2}}$, 
\begin{itemize}
    \item $\mathfrak{F}_{(r_{n})^3}\left( {V_i^{n}} \right)$ is $G$-clopen uniformly bounded by $s_{n}$,
    \item ${\mathfrak{F}_{(a_{n})^6}}\left( {V_i^{n}} \right)$ is $G$-clopen uniformly bounded by $b_{n}$.
\end{itemize}
Add reasonably fast growing conditions so that for any $n \in \omega$,
${r_{n}} \supset {{\tilde b}_{n - 1}}: = \prod\nolimits_{i = 0}^{n-1} {{a_i}^2{b_i}{a_i}^2}$
and ${r_{n}}{s_{n}}{r_{n}} \subset {a_{n}} \subset {r_{n}}{b_{n}}{r_{n}}$. Fix $i \in (d+1)^2$. By modifying the proof of Lemma \ref{Fractalization Lemma II} with ${\{ V_i^{n}\} _{{n} \in \omega}}$, we can construct the sequence of clopen sets ${\{ U_i^{n}\} _{{n} \in \omega}}$ in $X$ such that 
\begin{enumerate}
    \item For any $n \in \omega$, $V_i^{n} \subseteq U_i^{n} \subseteq B(V_i^{n};{{\tilde b}_{n - 1}})$,
    \item For any $n \in \omega$, ${\mathfrak{F}_{r_{n}}}(U_i^{n})$ is $G$-clopen uniformly bounded by
    \par $r_{n} s_{n} r_{n}$,
    \item For any $n \in \omega$, ${\mathfrak{F}_{a_{n}}}(U_i^{n})$ is $G$-clopen uniformly bounded by 
    \par $r_{n} b_{n} r_{n}$,
    \item (hit or miss property) For any $n \in m \in \omega$ and $x \in U_i^{n}$, \par ${B(x;{r_n})} \cap U_i^{m} = \emptyset$ or $B(x;{r_n}) \subseteq U_i^{m}$,
    \item \textup{(}crusted toast property\textup{)} For any $n \in m \in \omega$ and a ${\mathfrak{F}_{r_n}}({U^n_i})$-class $D$, either $B(D;r_n) \cap {U^{m}_i} = \emptyset$ or $B(D;r_n)$ is ${\mathfrak{F}_{r_n}}({U^{m}_i})$-related.
\end{enumerate} 
Define $X_i \subseteq X$ such that $X_i(x) \Leftrightarrow (\exists ^\infty n) U^n_i(x)$. Then $X_i$ is a $G$-invariant (using the hit or miss property) $G_\delta$ subset of $X$ and $\{ X_i \}_i$ covers $X$. Note that ${X_{i}}$ as a subspace of $X$ is zero-dimensional second countable Hausdorff space.
 \par
For the rest of the proof, fix $i<(d+1)^2$ and let $S=\{\mathbf e_1,\ldots,\mathbf e_d\}$ be the standard basis of $\mathbb Z^d$. Let $A=\{1_G\}\cup S\cup S^{-1}$. Add a fast growing condition on $r_0$ so that $A^3\subseteq r_0$. For each $n\in\omega$, let $E_n=\mathfrak F_{r_n}(U_i^n\cap X_i)$. Then $E_n$ is a uniformly bounded $G$-clopen equivalence relation on its field. Let $T_i^n$ be a clopen transversal for $E_n$.

We show the following. Let $D$ be an $E_n$-class and $D'$ an $E_m$-class, where $n<m$. If $\rho_S(D,D')\leq 3$, then $B_{\rho_S}(D;3)\subseteq D'$.
To see this, note that $A^3\subseteq r_n\subseteq r_m$ and $X_i$ is $G$-invariant. Thus, $B(D;r_n)$ meets $D'$. Since $\rho_S(D,D')\leq 3$ by assumption, by (5), $B(D;r_n)$ is contained in the $E_m$-class $D'$. Note that for a fixed $n$, distinct $E_n$-classes have
$\rho_S$-distance at least $4$.

From the above, we can easily show that $\{E_n\}_n$ is a continuous crusted toast on $X_i$.

Let $D_n=B_{\rho_S}(\textup{Field}(E_n);1)$. Then $D_n$ is clopen in $X_i$. Also, it is easy to see that for each $x\in D_n$, there is a unique $E_n$-class $D$ such that $\rho_S(x,D)\leq 1$. 
Let $\bar k_n(x)\in\mathbb Z^d$ be the unique element such that $\bar k_n(x)\cdot x\in T_i^n\cap D$. For $\bar k_n(x)=(k_1,\ldots,k_d)$, define
\[
p_n(x)=(k_1+\cdots+k_d)\pmod 2
.
\]
Then $p_n:D_n\to 2$ is continuous
(For every fixed $\bar k\in\mathbb Z^d$,
\[
\begin{aligned}
\{x\in D_n:\bar k_n(x)=\bar k\}
=
\bigcup_{a\in A}
\bigl\{x\in X_i:\,
 &a\cdot x\,E_n\,\bar k\cdot x \text{ and }\bar k\cdot x\in T_i^n
\bigr\}
\end{aligned}
\]
). Also, if $x,y\in D_n$ and $y=s\cdot x$ for
some $s\in S\cup S^{-1}$, then since there are unique $E_n$-classes $D$ and $D'$ such that $\rho_S(x,D)\leq 1$ and $\rho_S(y,D')\leq 1$, $\rho_S(D,D')\leq 3$ so $D = D'$. Therefore, $\bar k_n(x)\cdot x = \bar k_n(y)\cdot y$ so that $\bar k_n(y)=\bar k_n(x)-s$, and therefore $p_n(y)=1-p_n(x)$. 

Now let
\[
\begin{aligned}
B_n:=\partial E_n\ \cup\
\bigl\{x\in D_n\setminus\operatorname{Field}(E_n):\,
 &\exists s\in S\cup S^{-1}\\
 &s\cdot x\in\partial E_n
 \text{ and }p_n(s\cdot x)=1
\bigr\}
\end{aligned}
\]
and let
\[
I_n:=
\operatorname{int}E_n
\setminus
\left(
\bigcup_{\ell<n}U_i^\ell
\ \cup\
\bigcup_{\ell<n}B_\ell
\right)
.
\]
Since $\partial E_n$, $\operatorname{int}E_n$ and $D_n$ are clopen, and $p_n$ is continuous, both $B_n$ and $I_n$ are clopen as well. Note that $B_n\cap\operatorname{Field}(E_n)=\partial E_n$, so that $B_n \subseteq D_n$. Moreover, if $x\in B_n\setminus\operatorname{Field}(E_n)$, then $p_n(x)=0$.

We claim that for $n<m$, $B_{\rho_S}(D_n;1)\cap B_m=\emptyset$.
Assume otherwise, and let $z\in B_{\rho_S}(D_n;1)\cap B_m$. There is an $E_n$-class $C$ with $\rho_S(z,C)\leq 2$. Since $B_m\subseteq D_m$, there is an $E_m$-class $C'$ with $\rho_S(z,C')\leq 1$. Hence $\rho_S(C,C')\leq 3$, so $B_{\rho_S}(C;3)\subseteq C'$. Since $\rho_S(z,C)\leq 2$, both $z$ and all its $S\cup S^{-1}$-translates belong to $C'$. Thus $z\in\operatorname{int}E_m$, contradicting $z\in B_m$. This proves the claim.

We now show that $\{B_n,I_n:n\in\omega\}$ is pairwise disjoint and covers $X_i$. To see this, note that for each $n$, $B_n\cap I_n=\emptyset$. Also, for $n<m$, $B_m$ and $I_m$ are disjoint from $B_n\cup I_n$ since $B_n\cup I_n\subseteq D_n$. This proves disjointness. Let $x\in X_i$. Since $X_i=\limsup_n U_i^n$, there is a least $n$ such that $x\in U_i^n$. If $x\in B_\ell$ for some $\ell<n$, then we're done. Otherwise, if $x\in\partial E_n$, then $x\in B_n$ and if $x\in\operatorname{int}E_n$, then $x\in I_n$. Therefore, $X_i=\bigcup_{n\in\omega}(B_n\cup I_n)$.

Define $c:X_i\to 3$ by
\[
c(x)=
\begin{cases}
0,&x\in I_n\text{ and }p_n(x)=0
   \text{ for some }n,\\
1,&x\in I_n\cup B_n\text{ and }p_n(x)=1
   \text{ for some }n,\\
2,&x\in B_n\text{ and }p_n(x)=0
   \text{ for some }n.
\end{cases}
\]
Then $c$ is well-defined. We show that $c$ is a continuous $3$-coloring. Since each $B_n$ and $I_n$ is
clopen and each $p_n$ is continuous, $c$ is
continuous. To see that $c$ is a coloring, let $x,y\in X_i$ and assume that $y=s\cdot x$ for some $s\in S\cup S^{-1}$. Let $n,m$ be the unique indices such that $x\in B_n\cup I_n$ and $y\in B_m\cup I_m$. Without loss of generality, $n\leq m$. First assume $n=m$. Then $p_n(x)\neq p_n(y)$, so that $c(x)\neq c(y)$. Next assume $n<m$. Since $x\in D_n$, $y\notin B_m$ so $y\in I_m$. Therefore, $c(y) = 0 \textup{ or } 1$ and $y\notin\operatorname{Field}(E_n)$. If $x\in I_n$, then $x\in\operatorname{int}E_n$, so $xE_ny$. This contradicts $y\notin\operatorname{Field}(E_n)$. Therefore, $x\in B_n$. Assume that $p_n(x)=1$. Since $p_n$ is $0$ on $B_n\setminus\operatorname{Field}(E_n)$, we have $x\in\partial E_n$. But $y$ is outside $\operatorname{Field}(E_n)$ and is adjacent to this odd boundary point. The definition of $B_n$ therefore gives $y\in B_n$, again a contradiction. Hence $p_n(x)=0$, so $c(x)=2$. Therefore, $c(x)\neq c(y)$.

\end{proof}

\begin{Example}
When $X = F(2^{\mathbb{Z}^d})$ in Theorem \ref{piecewise-conti-chromatic-number}, the piecewise continuous chromatic number is exactly $3$. 

To see this, let $S=\{\mathbf e_1,\ldots,\mathbf e_d\}$ be a standard basis for $\mathbb{Z}^d$ and let $T(x) = \mathbf e_1 \cdot x$. Let $\{ V_i \}$ be a basic clopen basis for $2^{\mathbb{Z}^d}$. Consider $D_j=\bigcup_{k\in\mathbb Z}T^{2k}(V_j)$. Then this set is open. To show this set is dense in $2^{\mathbb{Z}^d}$, let $V$ be a basic clopen set of $2^{\mathbb{Z}^d}$. Then there are finite sets $s, s' \subset \mathbb{Z}^d$ such that for any $x \in 2^{\mathbb{Z}^d}$, $x \upharpoonright s$ and $x \upharpoonright s'$ determine whether $x$ is in $V$, $V_j$ or not. Take $k$ large enough so that $s$ and $(2k \cdot \mathbf e_1) + s'$ are disjoint. Then $V\cap T^{2k}(V_j)\ne\varnothing$. 

For $g \in \mathbb{Z}^d \setminus \{ 0\}$, it is easy to see that the set $C_g = \{x\in2^{\mathbb{Z}^d}:g\cdot x\ne x\}$ is open and dense in $2^{\mathbb{Z}^d}$. Therefore, by the Baire category theorem, let 
\[
x_0\in \bigcap_{g\in\mathbb{Z}^d \setminus \{ 0 \}}C_g \cap \bigcap_{j\in\omega}D_j
= X \cap \bigcap_{j\in\omega}D_j
\]
. Then the set $O=\{T^{2k}x_0:k\in\mathbb Z\}$ is dense in $2^{\mathbb{Z}^d}$. 

We show that for a $\mathbb{Z}^d$-invariant $Y \subseteq X$ containing $x_0$, its continuous chromatic number (of the restricted Schreier graph on $Y$) is $\geq 3$. To see this, suppose there is a continuous coloring $c: Y \rightarrow 2$. Then $\{T^{k}x_0:k\in\mathbb Z\} \subseteq Y$ and for $k \in \mathbb{Z}$, $c(T^{2k}(x_0)) = c(x_0)$. Note that $O$ is dense in $Y$. (For $i$, there is a $k \in \mathbb{Z}$ such that $T^{2k}(x_0) \in V_i$. Since $Y$ is invariant, $T^{2k}(x_0) \in Y$ as well.) Consider the set $\{ x \in Y : c(x) \ne c(x_0) \}$. This set is open in $Y$, so there is a $k \in \mathbb{Z}$ such that $c(T^{2k}(x_0)) \ne c(x_0)$, which is a contradiction.
\end{Example}

\begin{Question}
How small can we make the size of the finite $G$-invariant $G_\delta$ cover in the proof of Theorem  \ref{piecewise-conti-chromatic-number}?
\end{Question}

\subsection{{\ref{Continuous Embedding to E_0 Problem} is sometimes true}}

\begin{Theorem}\label{Zd-locally-finite-continuous-embedding}
Let $X$ be a zero dimensional second countable Hausdorff space with a
countable discrete group $G=\mathbb Z^d\times L$ continuously acting on
$X$, where $L$ is a countable locally finite group. Then
$E_G^X\sqsubseteq_c E_0$.
\end{Theorem}

\begin{proof}[Proof of Theorem \ref{Zd-locally-finite-continuous-embedding}]
\setcounter{Claim}{0}
\setcounter{WTS}{0}
By Lemma~\ref{embed into 2^wxG}, it suffices to prove the result for
\(X=2^{\omega\times G}\) with $G$ shift acting on it. Fix enumerations of \(G\) and \(\omega\times G\) as in Remark~\ref{embed into 2^wxG and lex orders}, with \(1_G\) first in \(G\). 

Identify \(\mathbb Z^d\) with \(\mathbb Z^d\times\{1_L\}\).
For \(H\leq\mathbb Z^d\), put
\[
 \begin{gathered}
 \widetilde{X_H}=\{x\in X:H\subseteq G_x\}, \qquad X_H=\{x\in X:G_x\cap\mathbb Z^d=H\}.
 \end{gathered}
\]
Both sets are \(G\)-invariant (Use \(G_{g\cdot x}=gG_xg^{-1}\)).
Also, \(\widetilde{X_H}\) is closed in $X$. Every element of \(H\) acts trivially on
\(\widetilde{X_H}\), so it is easy to check that there is an induced continuous action $(gH)\cdot x=g\cdot x$ for $g\in G$ and $x\in\widetilde{X_H}$. We use the canonical identification $G/H \equiv (\mathbb Z^d/H)\times L$. Also we identify $\widetilde{X_H}$ and $2^{\omega\times G/H}$ by the map 
\[
 \varphi_H:\widetilde{X_H}\rightarrow 2^{\omega\times G/H},
 \qquad \varphi_H(x)(i,gH)=x(i,g).
\]
It is easy to show that this map is an equivariant homeomorphism. With this identification, we can also identify \(X_H\) with $F_{\mathbb{Z}^d/H}(2^{\omega\times G/H})$. Therefore, $X_H$ is dense in $\widetilde{X_H}$.

Fix finite subgroups \(L_n\) of \(L\) increasing to $L$. For $H \leq \mathbb{Z}^d$, \(\dim H\) is the minimal number of linearly independent elements of $H$ spanning $H$ (over $\mathbb{Q}$).

\begin{Claim} \label{claim-F^*_n}
Let \(H\leq\mathbb Z^d\) with $\dim H < d$, and let \(G_n=(\mathbb Z^d/H)\times L_n\leq G/H\).
Then there are finite symmetric sets \(s_n\subseteq G_n\) containing
\(1_{G/H}\) and $G_n$-clopen uniformly bounded (by $s_n$) equivalence relations \(\mathfrak F_n^*\) on
\(X_H\) such that
\begin{enumerate}
\item \label{claim-F^*_n-1} For any $x\in X_H$, $\{g\in G_n:x\mathfrak F_n^*g\cdot x\}\subseteq s_n$,
\item \label{claim-F^*_n-2} \(E_{G/H}^{X_H}=\liminf_n\mathfrak F_n^*\).
\end{enumerate}
\end{Claim}

\begin{proof}[Proof of Claim \ref{claim-F^*_n}]
Let \(k=d-\dim H\). By the fundamental theorem of finitely generated Abelian groups, $\mathbb{Z}^d /H \equiv \mathbb{Z}^k \times T_H$ for some finite abelian group $T_H$. Letting $K_n = T_H \times L_n$, $G_n=(\mathbb Z^d/H)\times L_n \equiv \mathbb{Z}^k \times T_H \times L_n = \mathbb{Z}^k \times K_n$. Identify $K_n$ as $\{ 0 \} \times K_n$ so that $K_n$ is a subgroup of $G_n$.

Note that \(\mathbb Z^d/H\) acts freely on \(X_H\). Therefore, $(G_n)_x\subseteq K_n$ for $x\in X_H$. (If $(z,u) \in G_n = \mathbb{Z}^k \times K_n$ and $(z,u) \cdot x = x$ where the order of $u$ is $q$, $(z,u)^q \cdot x = (qz,1_{K_n}) \cdot x$ and $1_{K_n} = (1_{T_H},1_{L_n})$. Since $x\in X_H$, $(qz, 1_{T_H}) \in \mathbb Z^d/H$ is the identity so that $qz = 0$. Therefore, $z = 0$ so that $(z,u) = (0,u) \in K_n$.)

\begin{WTS}\label{quotient-top-and-its-group-action}
Let \(p_n:X_H\to X_H/K_n\) be the orbit quotient map $p_n(x) = K_n \cdot x$, where the quotient is given its quotient topology. Then 
\begin{enumerate}
    \item $X_H/K_n$ is a zero dimensional second countable Hausdorff space,
    \item $\mathbb{Z}^k$ continuously and freely acts on $X_H/K_n$ by the induced action, $z \cdot p_n(x) = p_n((z,1) \cdot x)$.
\end{enumerate}
\end{WTS}

\begin{proof}[Proof of WTS \ref{quotient-top-and-its-group-action}]
Let $\{ V_i\}_i$ be a clopen basis for $X_H$. Then it is not hard to show that $\{ p_n (V_i)\}_i$ is a clopen basis for $X_H / K_n$ (Use the fact that for $V \subseteq X_H$, $p_n^{-1}p_n(V) = K_n \cdot V$). Therefore, $X_H/K_n$ is zero dimensional and second countable. To see it is Hausdorff, let $x, y \in X_H$ where $p_n(x) \ne p_n(y)$. Then $K_n \cdot x \cap K_n \cdot y = \emptyset$. Since $K_n$ is finite, there are disjoint open sets $U$, $V$ in $X_H$ containing $K_n \cdot x$ and $K_n \cdot y$ respectively. Let $U^* = \bigcap_{u \in K_n} u \cdot U$ and $V^* = \bigcap_{u \in K_n} u \cdot V$. Since $K_n$ is a group, both contain $K_n \cdot x$ and $K_n \cdot y$ respectively. Also, it is easy to see that they are disjoint and $K_n$-invariant.

It is easy to see that the action defined above is well defined and is free. To show that this action is continuous, note that $p_n \circ T_z = \bar{T_z} \circ p_n$ where $T_z(x) = (z,1) \cdot x$ and $\bar{T_z}$ is the quotient lift of $T_z$. To see the freeness, if $z \cdot p_n(x) = p_n (x)$ for $x \in X_H$ and $z \in \mathbb{Z}^k$, there is an $h \in K_n$ such that $(z,h) \cdot x = x$. Since $(G_n)_x \subseteq K_n$, $z=0$.  
\end{proof}

From WTS \ref{quotient-top-and-its-group-action} and Theorem \ref{polycyclic asdmin coincides}, $\textup{asdim}_c(\mathbb{Z}^k \curvearrowright X_H/K_n) = k$.

\begin{WTS}\label{asymptotic-property-G_n}
For any finite symmetric
\(c\subseteq G_n\) containing the identity, there is a clopen
cover \(\mathcal V^n=\{V_i^n:i\in k+1\}\) of \(X_H\) such that for any $i \in k+1$, $V_i^n$ is $K_n$-invariant and the $c$-hopping equivalence relation $\mathfrak{F}_c (V_i^n)$ is uniformly bounded.
\end{WTS}

\begin{proof}[Proof of WTS \ref{asymptotic-property-G_n}]
Let $c'$ be the projection of $c$ to $\mathbb{Z}^k$. Then since $\textup{asdim}_c(\mathbb{Z}^k \curvearrowright  X_H/K_n) = k$, there is a clopen cover \({\mathcal V'}^n=\{{V'}_i^n:i\in k+1\}\) of $ X_H/K_n$ such that for any $i \in k+1$, $\mathfrak{F}_{c'} ({V'}_i^n)$ is uniformly bounded by a finite $b_i$. Take \(\mathcal V^n=\{ V^n_i = p_n^{-1}({V'}_i^n) :i\in k+1\}\). Then $V^n_i$ is $K_n$-invariant and $\mathfrak{F}_{c} ({V}_i^n)$ is uniformly bounded by $b_i \times K_n$.
\end{proof}

We construct the fast growing finite  symmetric subsets of $G/H$ containing the identity, 
\[
\begin{aligned}
\{1_{G/H}\} = \tilde{b}_{-1} 
  &\subset \subset r_0 \subset \subset a_0 \subset \subset b_0 \subset \subset \tilde{b}_0 \subset \subset \cdots \\
  &\subset \subset \tilde{b}_{n-1} \subset \subset r_n \subset \subset a_n \subset \subset b_n \subset \subset \tilde{b}_n \subset \subset \cdots
\end{aligned}
\]
along with finite clopen covers \(\mathcal V^n = \{ V^n_i : i \in k+1 \} \) of $X_H$ as follows. We construct in a way so that $r_n$, $a_n$, $b_n$ are of the form \(([-q,q]^k\cap\mathbb Z^k)\times K_n\) for some $q$ and $r_n$ increases to $G/H$. If $\tilde b_{n-1}$ is defined, let $a_n \subseteq G_n$ fast grow so that $\tilde b_{n-1}(r_n)^2\subseteq a_n$. Using WTS \ref{asymptotic-property-G_n} for $c = (a_n)^6$, there is a clopen cover \(\mathcal V^n = \{ V^n_i : i \in k+1 \} \) of $X_H$ such that for any $i \in k+1$, $V^n_i$ is $K_n$-invariant and $\mathfrak{F}_{c} ({V}_i^n)$ is uniformly bounded by, say, finite $b_n \subseteq G_n$. Let $b_n$ fast grow so that $\tilde b_{n-1}=\prod_{j<n}(a_j)^2b_j(a_j)^2 \subseteq b_n$. This completes the construction. Note that since abelian factors of $G/H$ commute and \(K_iK_j=K_jK_i=K_{\max(i,j)}\), \(\tilde b_{n-1}\) is symmetric.

\begin{WTS}\label{G_n-F_c(V)-unif-bdd-implies-G_n-clopen}
Let $V$ be a clopen subset of $X_H$ and let $c$ be a symmetric finite subset of $G_n$ containing $K_n$. Then if $\mathfrak{F}_c(V)$ is uniformly bounded, then $\mathfrak{F}_c(V)$ is $G_n$-clopen.
\end{WTS}
\begin{proof}[Proof of WTS \ref{G_n-F_c(V)-unif-bdd-implies-G_n-clopen}]
Let $\mathfrak{F}_c(V)$ be uniformly finite by $N$. It is enough to show the following. For $g \in G_n$,
\begin{equation}
x\mathfrak{F}_c(V)g \cdot x
\iff
\begin{array}{l}
\text{there exist }0\le \ell\le N
\text{ and }u_1,\dots,u_\ell\in c\\[1mm]
\text{such that }u_\ell\cdots u_1=g,\text{ and}\\[1mm]
(u_j\cdots u_1) \cdot x\in V\quad(0\le j\le\ell).
\end{array}
\end{equation}
To see this, assume $x\mathfrak{F}_c(V)g \cdot x$. Then there are $l \leq N-1$ and $u_1,u_2, \cdots u_{l} \in c$ such that for any $i \in l+1$, $u_i u_{i-1} \cdots u_1 \cdot x \in V$ (without loss of generality, we can make this path simple with length $l \leq N-1$). Let $w = u_l u_{l-1} \cdots u_1$. Then $g \cdot x = w \cdot x $ so $g w^{-1} \in (G_n)_{w \cdot x} \subseteq K_n \subseteq c$. Let $k \in K_n$ such that $gw^{-1} = k$. Then $g = kw = k u_l u_{l-1} \cdots u_1 $. Let $u_{l+1} = k$. Note that $l+1 \leq N$.
\end{proof}

Now we do the fractalization construction as in Lemma \ref{Fractalization Lemma II}. 
By Remark~\ref{hop bound}, $\mathfrak F_{(a_n)^2}(B(V_i^n;(a_n)^2))$ is uniformly bounded by \((a_n)^2b_n(a_n)^2\), so by WTS \ref{G_n-F_c(V)-unif-bdd-implies-G_n-clopen}, it is $G_n$-clopen. For \(i\in k+1\) and \(A\subseteq X_H\), define
\[
 s_{i,n}(A)=A\cup
 \bigl[A\cap B(V_i^n;(a_n)^2)\bigr]_{
       \mathfrak F_{(a_n)^2}(B(V_i^n;(a_n)^2))}.
\]
Then it is easy to see that $A\subseteq s_{i,n}(A)\subseteq B(A;(a_n)^2b_n(a_n)^2)$ and if \(A\) is clopen in \(X_H\), so is \(s_{i,n}(A)\).
Define
\[
 U_i^n=s_{i,0}\circ\cdots\circ s_{i,n-1}(V_i^n),\qquad
 \mathcal U^n=\{U_i^n:i\in k+1\}.
\]
Then as in the proof of Lemma \ref{Fractalization Lemma II}, $V_i^n\subseteq U_i^n\subseteq B(V_i^n;\tilde b_{n-1})$ and $\mathfrak F_{(r_n)^2}(U_i^n)$ is uniformly bounded by $s_n:=a_nb_na_n$, so that $G_n$-clopen by WTS \ref{G_n-F_c(V)-unif-bdd-implies-G_n-clopen}. Therefore $\mathcal U^n$ is a clopen cover of $X_H$.
\begin{WTS}\label{hit-or-miss}
If $n < m$ and $x \in U_i^n$, $B(x;(r_n)^2)$ hits or misses $U_i^m$.
\end{WTS}
\begin{proof}[Proof of WTS \ref{hit-or-miss}]
The proof is similar to Lemma \ref{Fractalization Lemma II}.
\end{proof}
Define an equivalence relation $\mathfrak F_n^*$ on $X_H$ such that
\[
 x\mathfrak F_n^*y\quad\Longleftrightarrow\quad
 (\forall i\in k+1)\,
 [x\mathfrak F_{(r_n)^2}(U_i^n)y\text{ or }x,y\notin U_i^n].
\]
Then $\mathfrak F_n^*$ is $G_n$-clopen. Since it is not hard to see that each \(\mathfrak F_n^*\)-class is in some $\mathfrak F_{(r_n)^2}(U_i^n)$-class, it is uniformly bounded by $s_n$. 

To prove (\ref{claim-F^*_n-1}) of Claim \ref{claim-F^*_n-1}, assume \(x\mathfrak F_n^*g\cdot x\) for some $g \in G_n$. Then \(g\cdot x=h\cdot x\) for some \(h\in s_n\). Then $h^{-1}g \in (G_n)_x \subseteq K_n$ so $h$ and $g$ have the same $\mathbb{Z}^k$-coordinate. Since $s_n$ is of the form \(([-q,q]^k\cap\mathbb Z^k)\times K_n\), $g \in s_n$ as well. This proves (\ref{claim-F^*_n-1}).

Finally, to prove (\ref{claim-F^*_n-2}) of Claim \ref{claim-F^*_n-2}, let $x E^{X_H}_{G/H} y$ so that $g \cdot x = y$ for some $g \in G/H$ and let \(r\subseteq G/H\) be a finite symmetric set containing the identity and $g$. Fix \(N\)
with \(r\subseteq r_N\). 

We show that for any $i\in k+1$, there is at most one $n>N$ such that $U_i^n$ divides $B(x;r)$. Assume otherwise. Let $N<n<m$ such that both $U_i^n$ and $U_i^m$ divide $B(x;r)$. Take $z\in U_i^n\cap B(x;r)$. Since $r$ is symmetric, $B(x;r)\subseteq B(z;r^2)\subseteq B(z;(r_n)^2)$. Since $U_i^m$ divides $B(x;r)$, $B(z;(r_n)^2)$ meets $U_i^m$. By WTS~\ref{hit-or-miss}, since $z\in U_i^n$, we have $B(z;(r_n)^2)\subseteq U_i^m$. Hence $B(x;r)\subseteq U_i^m$, which contradicts that $U_i^m$ divides $B(x;r)$.

Therefore, since there are only finitely many $i\in k+1$, for large $m$, $B(x;r)$ hits or misses every $U_i^m$. Since $x,y\in B(x;r)$ and $g\in r\subseteq (r_m)^2$, for every $i\in k+1$, either $x,y\notin U_i^m$ or $x\mathfrak F_{(r_m)^2}(U_i^m)y$. Thus $x\mathfrak F_m^*y$ for sufficiently large $m$.

\end{proof}

\begin{Claim}\label{n_H,s_H-construction}
For \(H\leq\mathbb Z^d\) with $\dim H < d$, there are continuous maps
\[
 n_H(m,\cdot):\widetilde{X_H}\to\{-1,0,\ldots,m\},\qquad
 s_H(m,\cdot):\widetilde{X_H}\to\widetilde{X_H}\quad(m\in\omega)
\]
(and \(n_H(-1,x)=-1\), \(s_H(-1,x)=x\)) such that
\begin{enumerate}
    \item Each $s_H(m,\cdot)$ is uniformly bounded. 
    \item Each $n_H(\cdot, x)$ is non-strictly increasing and if $n_H(m,x)=n_H(m-1,x)$, then $s_H(m,x)=s_H(m-1,x)$.
    \item If \(x\in X_H\), then \(n_H(m,x)\to\infty\) as $m \rightarrow \infty$.
    \item If \(x\in\widetilde{X_H}\setminus X_H\), for large $m$, both \(n_H(m,x)\) and \(s_H(m,x)\) are eventually constant. Denote these constant values as $n_H(x)$ and $s_H(x)$.
    \item If \(x,y\in X_H\) and \(xE_G^Xy\), then \par
$\begin{gathered}
 (\forall^\infty m) \,\, n_H(m,x)=n_H(m,y), \,\, s_H(m,x)=s_H(m,y)
\end{gathered}$.
\end{enumerate}
\end{Claim}

\begin{proof}[Proof of Claim \ref{n_H,s_H-construction}]
Take \(G_n,s_n,\mathfrak F_n^*\) from Claim \ref{claim-F^*_n}.

For $n$, define $A^*_n : X_H \rightarrow \mathcal{P}(s_n)$ such that $A^*_n(x) = \{ g \in s_n : x \mathfrak{F}_n^* g \cdot x \}$. Note that $A^*_n(x) = \{ g \in G_n : x \mathfrak{F}_n^* g \cdot x \}$ by Claim \ref{claim-F^*_n}, $1_{G/H} \in A^*_n(x)$, and for $g \in A^*_n(x)$, $A^*_n(g \cdot x) = A^*_n(x) g^{-1}$. Also note that $x \mathfrak{F}_n^* y \Leftrightarrow y \in A^*_n(x) \cdot x \,\, \Leftrightarrow \,\, x \in A^*_n(y) \cdot y$.

For $n$, since $s_n$ is finite, there are only finitely many $A^*_n(x)$ for $x \in X_H$, there are finitely many finite subsets $S \subseteq G/H$ and $O_{S}$ open in $\widetilde{X_H}$ such that $O_S \cap {X_H} = \{ x \in {X_H} : A^*_n(x) = S \}$. Such $O_S$ are pairwise disjoint. For all other finite $S \subseteq G/H$, set $O_S = \emptyset$.

Enumerate the nonidentity elements of \(\mathbb Z^d/H\) as
\(u_1,u_2, \cdots \) and let $P_n=\{x\in\widetilde{X_H}: \forall j = 1,2,\cdots, n \,\, u_j\cdot x\ne x \}$ for $n \in \omega$ and \(P_0=\widetilde{X_H}\). Each \(P_n\) is open, contains
\(X_H\), decreases to \(X_H\) and is \(G/H\)-invariant, since the \(u_j\) commute with every element in $G/H$. Define
\[
 \widetilde {U_n^*}
 =P_n\cap\bigcup_{S\subseteq s_n}
   \left(O_S\cap\bigcap_{g\in S}g^{-1}\cdot O_{Sg^{-1}}\right).
\]
($P_n$ is used to make the strong dichotomy (WTS \ref{Strong-Dichotomy}), and the rest is used to make $\widetilde{\mathfrak{F}_n^*}$ an equivalence relation.) \(\widetilde {U_n^*}\) is open in \(\widetilde{X_H}\) and contains \(X_H\).
Define the map $\widetilde {A_n^*} : \widetilde {U_n^*} \rightarrow \mathcal{P}(s_n)$ such that $\widetilde {A_n^*}(x)=S$ where $x\in\widetilde {U_n^*}\cap O_S$. Such a map is well defined because the nonempty $\{ O_S\}$ are pairwise disjoint. Note that the restriction of $\widetilde {A_n^*}$ to $X_H$ is $A_n^*$. Also, it is not hard to show that for $x \in \widetilde {U_n^*}$ and $g \in \widetilde {A_n^*}(x)$, $g \cdot x \in \widetilde{U^*_n}$ and $\widetilde {A_n^*}(g \cdot x) = \widetilde {A_n^*}(x) g^{-1}$. From this, $\{ \widetilde {A_n^*}(x) \cdot x : x \in \widetilde {U_n^*} \}$ partitions $\widetilde {U_n^*}$. Define the equivalence relation $\widetilde {\mathfrak{F}_n^*}$ on $\widetilde {U_n^*}$ such that $x \widetilde {\mathfrak{F}_n^*} y \Leftrightarrow y \in \widetilde {A_n^*}(x) \cdot x \,\, \textup{or} \,\, x \in \widetilde {A_n^*}(y) \cdot y$. Then all the equivalence classes of $\widetilde {\mathfrak{F}_n^*}$ are of the form $\widetilde {A_n^*}(x) \cdot x$ and the restriction of $\widetilde {\mathfrak{F}_n^*}$ to $X_H$ is $\mathfrak{F}_n^*$. 

\begin{WTS}[Strong Dichotomy]\label{Strong-Dichotomy}
Let \(x\in \widetilde{X_H}\).
\begin{enumerate}
    \item If $x \in X_H$, then for a finite symmetric \(r\subseteq G/H\)
containing the identity, $(\forall^\infty n) \,\, B(x;r)$ is $\mathfrak F_n^*$-related.
    \item If $x\in \widetilde{X_H} \setminus X_H$,  $(\forall^\infty n)$ $G/H \cdot x$ is disjoint from $\widetilde {U_n^*}$.
\end{enumerate}
\end{WTS}
\begin{proof}[Proof of WTS \ref{Strong-Dichotomy}]
The first follows from Claim \ref{claim-F^*_n}. For the second part, if $x\in \widetilde{X_H} \setminus X_H$, there is a $u_j$ fixing $x$. Since $u_j$ commutes with all the elements in $G/H$, $u_j$ fixes all the elements of the orbit of $x$. Therefore, for $n \geq j$, the orbit of $x$ is disjoint from $P_n$. 
\end{proof}

Fix a countable clopen basis \((N_j)_{j\in\omega}\) of
\(\widetilde{X_H}\), and set
\[
 N_{n,m}=\bigcup\{N_j : j \leq m \,\, \& \,\, N_j\subseteq\widetilde U_n^*\},
 \qquad
 \widetilde {U_{n,m}^*}
 =\{x\in N_{n,m}:\widetilde {A_n^*}(x)\cdot x\subseteq N_{n,m}\}.
\]
Both are clopen in \(\widetilde{X_H}\) and increase to $\widetilde {U_n^*}$ (To see why $\widetilde {U_{n,m}^*}$ is clopen, $x \in \widetilde {U_{n,m}^*} \Leftrightarrow \exists S \subseteq s_n \,\, \widetilde {A_n^*}(x) = S \,\, \& \,\, S \cdot x \subseteq N_{n,m}$.) In other words, both are ``clopen approximations" of $\widetilde {U_{n}^*}$.

For \(m,n\in\omega\), define a partial map on \(\widetilde{X_H}\) by
\[
 t_H(m,n,x)=
 \begin{cases}
 \min_{\leq_{\mathrm{lex}}}[x]_{\widetilde{\mathfrak F_n^*}},
                  &x\in\widetilde {U_{n,m}^*}\\
 \uparrow        &x\notin\widetilde {U_{n,m}^*}
 \end{cases}
\]
and $t_H(m,-1,x)=x$, where \(\uparrow\) denotes an undefined value. It is continuous on
its clopen domain. Note that if $t_H(m,n,x) \ne \uparrow$, then for $m' \geq m$, $t_H(m,n,x) = t_H(m',n,x)$. Also, if $x \widetilde{\mathfrak F_n^*} y$, then for $m$, $t_H(m,n,x) \ne \uparrow \,\, \Leftrightarrow \,\,  t_H(m,n,y) \ne \uparrow$ and if $t_H(m,n,x) \ne \uparrow$, $t_H(m,n,x) = t_H(m,n,y)$.

Now define
\begin{equation}\label{A3:s-definition}
 \begin{split}
 n_H(m,x)&=\max\bigl(\{-1\}\cup
             \{n \in m+1 : t_H(m,n,x)\ne\uparrow\}\bigr),\\
 s_H(m,x)&=t_H(m,n_H(m,x),x).
 \end{split}
\end{equation}
Both functions are continuous. Also, $n_H(\cdot,x)$ is non-strictly increasing. Therefore, we can equivalently define $s_H$ as
\[
 s_H(m,x)=
 \begin{cases}
 t_H(m,n_H(m,x),x),&n_H(m-1,x)<n_H(m,x),\\
 s_H(m-1,x),&n_H(m-1,x)=n_H(m,x),
 \end{cases}
\]
and $s_H(-1,x)=x$. We say $m$ is \textbf{active} at $x, H$ when $n_H(m-1,x)<n_H(m,x)$ and \textbf{passive} at $x, H$ when $n_H(m-1,x)=n_H(m,x)$. Since it satisfies
\[
 s_H(m,x)\in
 \left(\{1_{G/H}\}\cup\bigcup_{n\leq m}s_n\right)\cdot x,
\]
$s_H(m,\cdot)$ is uniformly bounded.

For \(x\in X_H\), fix $n$. Then \(x\in X_H \subseteq \widetilde {U^*_n}\) so that for large $m$, \(x\in \widetilde{U^*_{n,m}}\). Therefore, $t_H(m,n,x)\ne\uparrow$ so that $n_H(m,x) \geq n$. Since $n$ was arbitrarily fixed, $n_H(m,x) \rightarrow \infty$ as $m \rightarrow \infty$. For \(x\in\widetilde{X_H}\setminus X_H\), the strong dichotomy implies $m$ is passive for large $m$. Finally, let \(x,y\in X_H\) and \(xE_G^Xy\). Fix $N$ so that for every \(n\geq N\), \(x\mathfrak F_n^*y\). For large $m > n$, $t_H(m,n,x) \ne \uparrow \,\, \Leftrightarrow \,\,  t_H(m,n,y) \ne \uparrow$ and if $t_H(m,n,x) \ne \uparrow$, $t_H(m,n,x) = t_H(m,n,y)$. Therefore, $n_H(m,x) = n_H(m,y)$ so $s_H(m,x) = s_H(m,y)$. 

\end{proof}

\begin{Claim}\label{s_H-hat-construction}
Let $H \leq \mathbb{Z}^d$. Then there are uniformly bounded continuous maps \(\widehat s_H(m,\cdot):X\to X\)  such that for $x,y \in \widetilde{X_H}$, if $x E^X_G y$, then $(\forall^\infty m)$ $\widehat s_H(m,x) = \widehat s_H(m,y)$.
\end{Claim}
\begin{proof}[Proof of Claim \ref{s_H-hat-construction}]
If \(\dim H=d\), the quotient \(\mathbb Z^d/H\) is finite. The
groups \(G_m=(\mathbb Z^d/H)\times L_m\) are therefore finite
and increase to \(G/H\) (so that $G/H$ is locally finite). Define $\widehat s_H(m,x)$ as the lexicographically least element of $G_m\cdot x$. It is easy to see that this function is continuous. Note that for $x$ and $y$ $G$-related, $G_m \cdot x = G_m \cdot y$ for large $m$. Taking $C_m$ as the set of coset representatives of $G_m$, $G_m\cdot x = C_m \cdot x$. Therefore, $\widehat s_H(m,x)$ is uniformly bounded by $C_m$. Now we use the following lemma to extend this function to the whole $X$. 

\begin{Lemma}\label{conti-map-global-extension}
Let $X$ be a zero dimensional second countable Hausdorff space with a countable group $G$ continuously acting on $X$. Let \(Y\subseteq X\) be nonempty
and closed, and let \(s:Y\to X\) be continuous and uniformly bounded by a finite $K \subseteq G$. Then \(s\)
has a continuous extension uniformly bounded by $K$.
\end{Lemma}

\begin{proof}[Proof of Lemma \ref{conti-map-global-extension}]
Without loss of generality, $X$ is a $G$-invariant subspace of $2^{\omega \times G}$. 
Use the metric \(\rho(x,x')=2^{-j}\) from $2^{\omega \times G}$, where \(j\) is the first coordinate at which $x \ne x'$. 
Fix a continuous retraction \(r:X\to Y\) (See \cite{CDST}, Theorem 7.3). 

For $x \in X$, define $g_{\cdot}: X \rightarrow G$ such that $g_x$ is the smallest $g \in K$ such that $\forall h \in K \,\, \rho(g \cdot x, s(r(x))) \leq \rho(h \cdot x, s(r(x)))$, and define $\tilde{s}: X \rightarrow X$ such that $\tilde{s}(x) = g_x \cdot x$. Then $\tilde{s}$ is an extension of $s$. (If $s(x) = y$ with $x \in Y$, $s(r(x)) = s(x) = y$ so that there is the smallest $g \in K$ such that $s(r(x)) = g \cdot x$. In this case, $\rho(g \cdot x, s(r(x))) = 0$ so $\tilde{s}(x) = y$.) 

Now we are left to show that $\tilde{s}$ is continuous. Let $x \in X$. We show that $\tilde{s}$ is continuous at $x$. 
First consider the case where $\min_{g \in K} \rho(g \cdot x, s(r(x))) > 0$. For each $g \in K$, let $j_g$ be such that $\rho(g \cdot x, s(r(x))) = 2^{-j_g}$. Then the set $\{ x' : \rho(g \cdot x', s(r(x'))) = 2^{-j_g} \}$ is clopen so that there is an open neighborhood $U_g$ of $x$ in this set. Let $U = \bigcap_{g \in K} U_g$. Then $g_{x'} = g_x$ for $x' \in U$. (Let $x' \in U$. Note that $g_{x'}$ is the smallest $g \in K$ such that 
\[  
\forall h \in K \,\, \rho(g \cdot x, s(r(x))) = 2^{-j_g} \leq \rho(h \cdot x', s(r(x'))) = 2^{-j_h} = \rho(h \cdot x, s(r(x))).
\]
Therefore, $g_{x'} = g_x$.) Therefore, $\tilde{s}$ is continuous on $U$ so in particular, at $x$. 
Second, consider the case where $\min_{g \in K} \rho(g \cdot x, s(r(x))) = 0$. Fix a $g_0 \in K$ such that $g_0 \cdot x = s(r(x))$. Hence $\tilde{s}(x) = s(r(x))$. Consider a converging sequence $x_n \rightarrow x$. We show $\tilde{s}(x_n) \rightarrow \tilde{s}(x)$. Note that 
\[
\rho(\tilde{s} (x_n), \tilde{s} (x)) = \rho(\tilde{s} (x_n), s(r(x))) \leq \rho(\tilde{s} (x_n), s(r(x_n))) + \rho(s(r(x_n)), s(r(x)))
\]
and $\rho(s(r(x_n)), s(r(x))) \rightarrow 0$ as $n \rightarrow \infty$. Also note that 
\begin{align*}
\rho(\tilde{s} (x_n), s(r(x_n))) = \min_{g \in K} \rho(g \cdot x_n,  s(r(x_n))) \\
\leq  \rho(g_0 \cdot x_n, s(r(x_n))) & \rightarrow \rho(g_0 \cdot x, s(r(x))) = 0.
\end{align*}

This finishes the proof.
\end{proof}

Now fix \(H\) with \(\dim H<d\) and assume the reverse induction hypothesis for any subgroup \(H'\supsetneq H\) of $\mathbb{Z}^d$. Take $n_H$, $s_H$ from Claim \ref{n_H,s_H-construction}. Let $W_m^H = ((\omega \times G)\upharpoonright(m+1))$. Define $g'_H(m,\cdot): \widetilde{X_H} \rightarrow G$ such that
\begin{equation}\label{A3:period-test}
 \begin{split}
 g'_H(m,x)=\min\bigl\{g&\in(G\upharpoonright(m+1))
                            \cap(\mathbb Z^d\setminus H):\\
 &(g\cdot s_H(m-1,x))\upharpoonright W_m^H
                   =s_H(m,x)\upharpoonright W_m^H\bigr\}
 \end{split}
\end{equation}
with value \(1_G\) when the set is empty. Note that $g'_H(m,\cdot)$ is continuous. Define $\widehat s_H(m,\cdot): \widetilde{X_H} \rightarrow \widetilde{X_H}$ such that
\begin{equation}\label{A3:completed-s}
 \widehat s_H(m,x)=
 \begin{cases}
 \widehat s_{\langle H,g'_H(m,x)\rangle}(m,s_H(m,x))
       &\textup{If } x \text{ is }W_m^H\text{-nonfree in the stage } m,H,\\
 s_H(m,x),&\textup{If } x \text{ is }W_m^H\text{-free in the stage } m,H,
 \end{cases}
\end{equation}
where $x$ is $W_m^H$\textbf{-nonfree in the stage} $m,H$ when $m$ is passive and $g'_H(m,x)\ne1_G$, and $W_m^H$\textbf{-free in the stage} $m,H$ when $m$ is active or $g'_H(m,x)=1_G$. 
Also, \(\langle H,g'_H(m,x)\rangle\) is a subgroup of \(\mathbb Z^d\) and $ \widehat s_{\langle H,g'_H(m,x)\rangle}(m,\cdot)$ is already defined by the reverse induction hypothesis. Note that $\widehat s_H(m,\cdot)$ is continuous. Let $s_H(m,\cdot)$ be uniformly bounded by a finite $b \subseteq G$ containing the identity. By the reverse induction hypothesis, assume $\widehat s_{\langle H , u \rangle}(m,\cdot)$ is uniformly bounded by a finite $a^{\langle H , u \rangle}_m \subseteq G$ containing the identity, where $u \in \mathbb{Z}^d\setminus H$ and $\langle H , u \rangle$ strictly contains $H$. Then it is easy to see that $\widehat s_H(m,\cdot)$ is uniformly bounded by $a^H_m$, where 
\[
 a^H_m = b\ \cup\!
 \bigcup_{u\in(G\upharpoonright(m+1))\cap(\mathbb Z^d\setminus H)}
       a_m^{\langle H,u\rangle}b
.
\]
Since $\widetilde{X_H}$ is closed in $X$, by Lemma \ref{conti-map-global-extension}, extend $\widehat s_H(m,\cdot)$ to the whole $X$, retaining the same notation. 
Let \(x,y\in\widetilde{X_H}\) with \(xE_G^Xy\). First assume \(x\in X_H\). Then \(y\in X_H\) as well. Take $m$ large so that $s_H(m-1,x) = s_H(m-1,y)$, $n_H(m-1,x) = n_H(m-1,y)$, $s_H(m,x) = s_H(m,y)$ and $n_H(m,x) = n_H(m,y)$. Then $g'_H(m,x) = g'_H(m,y)$ so that $\widehat s_H(m,x) = \widehat s_H(m,y)$. Next assume \(x\notin X_H\) so that also \(y\notin X_H\). Then for large $m$, $s_H(m,x) = s_H(x)$, $s_H(m,y) = s_H(y)$, $n_H(m,x) = n_H(x)$ and $n_H(m,y) = n_H(y)$. Let $u$ be the least element in \(\mathbb Z^d \setminus H\) fixing $x$. Since $u$ commutes with all the elements in $G$, $u$ is the least element in \(\mathbb Z^d \setminus H\) fixing $y$, $s_H(x)$ and $s_H(y)$ as well. Take $m$ larger as necessary so that $u \in G \upharpoonright (m+1)$. Then $g'_H(m,x)=g'_H(m,y)=u$. Let \(H'=\langle H,u\rangle\). Then \(s_H(x),s_H(y) \in \widetilde{X_{H'}}\). Using the reverse induction hypothesis, taking $m$ larger if necessary,
\[
 \widehat s_H(m,x)=\widehat s_{H'}(m,s_H(x))
                 =\widehat s_{H'}(m,s_H(y))=\widehat s_H(m,y).
\]

\end{proof}

Take \(H=\{\mathbf0\}\), so \(\widetilde{X_H}=X\), and write
\(\widehat s_m=\widehat s_{\{\mathbf0\}}(m,\cdot)\). The proof is complete by Lemma \ref{unif-bdd-conti-map-implies-continuous-embedding-into-E0}.

\begin{Lemma}\label{unif-bdd-conti-map-implies-continuous-embedding-into-E0}
Let $X$ be a zero dimensional second countable Hausdorff space with a countable group $G$ continuously acting on $X$. Assume there are uniformly bounded continuous functions \(\widehat s_m:X\to X\), $m \in \omega$, such that if $x E^X_G y$, then $(\forall^\infty m)$ $\widehat s_m(x) = \widehat s_m(y)$. Then \(E_G^X\sqsubseteq_c E_0\).
\end{Lemma}

\begin{proof}[Proof of Lemma \ref{unif-bdd-conti-map-implies-continuous-embedding-into-E0}]
Without loss of generality, $X$ is a $G$-invariant subspace of $2^{\omega \times G}$. Let $\widehat s_n$ be uniformly bounded by a finite $a_n \subseteq G$.

Define
\[
 xR_ny\quad\Longleftrightarrow\quad
 (\forall j\geq n)\ \widehat s_j(x)=\widehat s_j(y)
\]
and $K_n=a_n^{-1}a_n$. Note that \(K_n\) is a finite symmetric subset of \(G\) containing the identity and $R_n$ is a uniformly bounded (by $K_n$) equivalence relation on $X$, increasing to $E^X_G$. For $m \geq n$, define
\begin{align*}
 zR_{m,n}z'\,\,\Longleftrightarrow\,\, (\forall j  = n, n+1,\cdots m) \\
 \widehat s_j(z)\upharpoonright ((\omega \times G)&\upharpoonright m+1)
      =\widehat s_j(z')\upharpoonright ((\omega \times G)\upharpoonright m+1).
\end{align*}
These are equivalence relations clopen in \(X\times X\).
For fixed \(n\), $R_{m,n}$ decrease to $R_n$.

We define $f_{m,n}$ for $-1\leq n \leq m \in \omega$ as follows.
Let \(f_{m,-1}(x)=x\). If \(f_{m,n-1}\) is defined for some \(n = 0,1,\cdots,m\), let
\(g_{m,n}(x)\) be the least \(g\in K_n\) satisfying
\[
f_{m,n-1}(x) R_{m,n}(g\cdot f_{m,n-1}(x))
\]
and
\[
(g\cdot f_{m,n-1}(x))\upharpoonright ((\omega \times G)\upharpoonright m+1)
 \leq_{\mathrm{lex}}(h\cdot f_{m,n-1}(x))\upharpoonright ((\omega \times G)\upharpoonright m+1)
 \]
 whenever $h\in K_n$ and $f_{m,n-1}(x) R_{m,n}(h\cdot f_{m,n-1}(x))$. 
$g_{m,n}$ is well defined, since \(1_G\in K_n\). 
Define
\[
 f_{m,n}(x)=g_{m,n}(x)\cdot f_{m,n-1}(x).
\]
By induction, these maps are continuous.

For every fixed \(n,x\), for large $m$, $g_{m,n}(x)$ is eventually constant and $f_{m,n}(x)=\min_{\leq_{\mathrm{lex}}}[x]_{R_n}$.
(Note that since $K_n$ is finite, \(\{g\in K_n: f_{m,n-1}(x) R_{m,n}g\cdot f_{m,n-1}(x) \}\) eventually decreases to be equal to \(\{g\in K_n: f_{m,n-1}(x) R_ng\cdot f_{m,n-1}(x)\}\) for large $m$. Take $m$ larger so that we can lexicographically strictly order \(\{g\in K_n: f_{m,n-1}(x) R_ng\cdot f_{m,n-1}(x) \}\).)

Let \(f_m=f_{m,m}\), \(f_{-1}(x)=x\), and
\[
 g_m(x)=\bigl(g_{m,m}(x)\cdots g_{m,0}(x)\bigr)
        \bigl(g_{m-1,m-1}(x)\cdots g_{m-1,0}(x)\bigr)^{-1},
\]
where the second product is \(1_G\) for \(m=0\). Then \(f_m,g_m\) are continuous and
\begin{equation}\label{A3:successive-translates}
 f_m(x)=g_m(x)\cdot f_{m-1}(x).
\end{equation}

We show that if $xE_G^Xy$, then $(\forall^\infty m)\ f_m(x)=f_m(y)\text{ and }g_m(x)=g_m(y)$.
Let \(xE_G^Xy\), and let \(n\) with \(xR_ny\). Take $m$ large so that for every $i \leq n$, $g_{m,i}(x)$ and $g_{m,i}(y)$ are eventually constant, \(f_{m,i}(x)= \min_{\leq_{\mathrm{lex}}}[x]_{R_i}\), \(f_{m,i}(y)= \min_{\leq_{\mathrm{lex}}}[y]_{R_i}\) and \(f_{m,n}(x)=f_{m,n}(y)\). Hence for \(n<j\leq m\), \(g_{m,j}(x)=g_{m,j}(y)\) and \(f_m(x)=f_m(y)\). Therefore, $g_{m',i}(x) = g_{m,i}(x)$ and $g_{m',i}(y) = g_{m,i}(y)$ for $m' > m$ and $i \leq n$. This gives us $g_{m'}(x) = g_{m'}(y)$ and $f_{m'}(x) = f_{m'}(y)$.

Denote
\[
 \begin{gathered}
 D_m=(K_m\cdots K_0)(K_{m-1}\cdots K_0)^{-1},\\
 W_m=(m+1)\times
       \bigl(D_mD_{m-1}\cdots D_0(G\upharpoonright(m+1))\bigr).
 \end{gathered}
\]
Then \(1_G\in D_m\) and \(g_m(x)\in D_m\) for all \(x\).
Define \(f:X\to\omega^\omega\) such that
\[
 f(x)=\langle f_0(x)\upharpoonright W_0,g_0(x)\rangle^{\frown}
      \langle f_1(x)\upharpoonright W_1,g_1(x)\rangle^{\frown}
      \langle f_2(x)\upharpoonright W_2,g_2(x)\rangle^{\frown}\cdots
\]
where each bracket is a suitable coding into $\omega$. Then $f$ is continuous.

If \(xE_G^Xy\), then \(f(x)E_0f(y)\) by the preceding argument.

Conversely, assume \(f(x)E_0f(y)\). Fix $N$ so that for any $m \geq N$, 
\[
 f_m(x)\upharpoonright W_m=f_m(y)\upharpoonright W_m\textup{ and }
 g_m(x)=g_m(y).
\]
Fix \((i,h)\in\omega\times G\). Take \(m\geq N,i\) large so that \(h\in G\upharpoonright(m+1)\). Let
\[
 g'=g_m(x)\cdots g_N(x)=g_m(y)\cdots g_N(y).
\]
Note that \((i,g'h) \in  W_m\). 
Iterating \eqref{A3:successive-translates} gives
\(f_m(z)=g'\cdot f_{N-1}(z)\) for \(z=x \textup{ or } y\). Therefore,
\[
 \begin{aligned}
 f_{N-1}(x)(i,h) &=f_m(x)(i,g'h)\\
                 &=f_m(y)(i,g'h)=f_{N-1}(y)(i,h).
 \end{aligned}
\]
Since \((i,h)\) was arbitrary, \(f_{N-1}(x)=f_{N-1}(y)\).

Lastly, if $f(x) = f(y)$, run the argument similar to the previous one with $N = 0$.
\end{proof}

\end{proof}